\documentclass[11pt,a4paper,reqno]{amsart}
\usepackage[utf8]{inputenc}
\usepackage[T1]{fontenc}
\usepackage{lmodern,combelow,accsupp}
\usepackage{amssymb,mathtools,needspace}

\DeclareRobustCommand{\Turcas}{\BeginAccSupp{method=hex,unicode,ActualText=021A00750072006300610219}\cb{T}urca\cb{s}\EndAccSupp{}}
\DeclareRobustCommand{\TurcasCaps}{\BeginAccSupp{method=hex,unicode,ActualText=021A00550052004300410218}\cb{T}URCA\cb{S}\EndAccSupp{}}

\usepackage[a4paper,margin=25mm,headsep=6mm]{geometry}
\usepackage{xcolor}
\definecolor{ink}{rgb}{0.06,0.18,0.32}
\usepackage[unicode,colorlinks,allcolors=ink,bookmarksnumbered]{hyperref}
\hypersetup{pdftitle={Quadratic fields and new points on curves},
  pdfauthor={Mugurel Barcau and George C. Țurcaș}}

\newtheorem{theorem}{Theorem}[section]
\newtheorem{proposition}[theorem]{Proposition}
\newtheorem{lemma}[theorem]{Lemma}
\newtheorem{corollary}[theorem]{Corollary}
\theoremstyle{definition}
\newtheorem{definition}[theorem]{Definition}
\numberwithin{equation}{section}

\newcommand{\F}{\mathbb F}
\newcommand{\Q}{\mathbb Q}
\newcommand{\Z}{\mathbb Z}
\newcommand{\PP}{\mathbb P}
\newcommand{\cO}{\mathcal O}
\newcommand{\Kbar}{\overline K}
\newcommand{\fa}{\mathfrak a}
\newcommand{\fb}{\mathfrak b}
\newcommand{\fc}{\mathfrak c}
\newcommand{\fd}{\mathfrak d}
\newcommand{\fl}{\mathfrak l}
\newcommand{\fm}{\mathfrak m}
\newcommand{\fn}{\mathfrak n}
\newcommand{\fp}{\mathfrak p}
\newcommand{\fq}{\mathfrak q}
\newcommand{\fr}{\mathfrak r}
\newcommand{\fs}{\mathfrak s}
\newcommand{\ft}{\mathfrak t}
\newcommand{\fP}{\mathfrak P}
\newcommand{\cB}{\mathcal B}
\newcommand{\cE}{\mathcal E}
\newcommand{\cW}{\mathcal W}
\newcommand{\cL}{\mathcal L}
\newcommand{\leg}[2]{\Bigl(\frac{#1}{#2}\Bigr)}
\newcommand{\sgn}[2]{[#1]_{#2}}
\DeclareMathOperator{\Gal}{Gal}
\DeclareMathOperator{\divisor}{div}
\DeclareMathOperator{\vol}{vol}
\newcommand{\Nm}{N}

\begin{document}

\title{Quadratic fields and new points on curves}

\author[Mugurel Barcau]{Mugurel Barcau\textsuperscript{1}}
\address[1]{Simion Stoilow Institute of Mathematics of the Romanian Academy,
  Bucharest, Romania}
\email{mugurel.barcau@imar.ro}

\author[George C. \TurcasCaps]{George C. \TurcasCaps\textsuperscript{2}}
\address[2]{Faculty of Mathematics and Computer Science,
  \BeginAccSupp{method=hex,unicode,ActualText=00420061006200650219002D0042006F006C007900610069}Babe\cb{s}-Bolyai\EndAccSupp{} University, Cluj-Napoca, Romania}
\email{george.turcas@ubbcluj.ro}

\makeatletter
\g@addto@macro\@setauthors{\begingroup
    \centering\footnotesize
    \def\author#1{\smallskip}
    \def\address#1#2{\textsuperscript{#1}\,\textit{#2}\par\nobreak}
    \def\email#1#2{\href{mailto:#2}{\texttt{#2}}\par}
    \addresses
  \endgroup
  \global\let\addresses\@empty
}
\makeatother

\subjclass[2020]{Primary 11G30; Secondary 11R11, 11R45, 11N36, 14H40}
\keywords{quadratic points, new points, Diophantine stability, quadratic twists,
hyperelliptic curves, Kummer configuration}

\begin{abstract}
Let $C$ be a smooth projective geometrically integral curve of genus
at least two over a number field $K$. We prove that $C(L)=C(K)$ for
$100\%$ of quadratic extensions $L/K$, ordered by the norm of the
relative discriminant. Up to norm $X$ the proportion of exceptions is
$O((\log X)^{-\delta})$ for some $\delta>0$. This proves the quadratic
case of Khawaja and Siksek's conjecture for projective curves. If
$C$ is hyperelliptic, almost all its quadratic twists by the
hyperelliptic involution have no $K$-points other than Weierstrass points.
We combine quadratic residue conditions at ramified primes with the
geometry of the symmetric square, using sixteen translates of a theta
divisor on the Jacobian in genus two.
\end{abstract}

\maketitle

\section{Introduction}

Let $C$ be a smooth projective geometrically integral curve of genus
$g\ge2$ over a number field $K$. By Faltings's theorem~\cite{Fa83},
$C(L)$ is finite for each finite extension $L/K$. As in \cite{KS25,LL18}, we say that a point
$P\in C(L)$ is \emph{new} over $L$ if $K(P)=L$.
For $[L:K]=2$ this means $P\notin C(K)$.

As $L$ varies, $C$ may acquire infinitely many new points. For
instance, if $C$ has a model $y^2=f(x)$ with $f$ squarefree, each
$x_0\in K$ gives a point over $K(\sqrt{f(x_0)})$. Since $C(K)$ is
finite, all but finitely many $x_0$ give quadratic extensions.
Infinitely many distinct fields occur, as each contributes only
finitely many points. This work is concerned with the proportion of all quadratic
extensions of $K$ containing a new point on $C$.

\begin{theorem}\label{thm:main}
Let $K$ be a number field and let $C/K$ be a smooth, projective,
geometrically integral curve of genus at least $2$. There exists
$\delta=\delta(C,K)>0$ such that, for all $X\ge 2$,
\[
  \#\bigl\{L/K \;:\; [L:K]=2,\ \ \Nm\fd_{L/K}\le X,\ \ C(L)\ne C(K)\bigr\}
  \;\ll_{C,K}\; \frac{X}{(\log X)^{\delta}}.
\]
Here $\fd_{L/K}$ is the relative discriminant of $L/K$, $\Nm$ is the
absolute norm, and quadratic extensions are counted up to
$K$-isomorphism.
\end{theorem}

There are $\asymp X$ quadratic extensions with $\Nm\fd_{L/K}\le X$
(Lemma~\ref{lem:families}). Thus $C(L)=C(K)$ for $100\%$ of quadratic
extensions $L/K$. In the terminology of Mazur and Rubin~\cite[Definition~1.1]{MR18},
$C$ is \emph{Diophantine-stable} for almost all such extensions.

Khawaja and Siksek~\cite[Definition~2 and Conjecture~3]{KS25}
conjecture that in each of their families of extensions $L/K$ of fixed
degree $n\ge2$, the fields $K(P)$ with $P\in C(\Kbar)$ have density
zero. In degree two the Galois group is always $S_2$, so their families
are specified by local conditions.

\begin{corollary}\label{cor:families}
Let $\Sigma$ be a finite set of places of $K$ and, for each $v\in\Sigma$,
let $\Lambda_v$ be an \'etale $K_v$-algebra of degree $2$. Let $\cL$ be the
set of quadratic extensions $L/K$ such that $L\otimes_KK_v\cong\Lambda_v$
for all $v\in\Sigma$. For $X$ sufficiently large and $\delta$ as in
Theorem~\ref{thm:main}, we have
\[
 \frac{\#\{L\in\cL:\Nm\fd_{L/K}\le X,\ C(L)\ne C(K)\}}
      {\#\{L\in\cL:\Nm\fd_{L/K}\le X\}}\;\ll\;\frac1{(\log X)^{\delta}} .
\]
The implied constant may depend on $C$, $K$ and the local conditions.
\end{corollary}

Returning to the example $y^2=f(x)$, suppose that $f\in K[x]$ is
squarefree of degree at least~$5$. For $d\in K^\times$ let $C_d$ be the
smooth projective model of $dy^2=f(x)$. If $d$ is a nonsquare, any
$K$-point of $C_d$ other than a Weierstrass point gives a new point
of $C_1$ over $K(\sqrt d)$. The field determines $d$ up to squares,
and hence $C_d$ up to $K$-isomorphism.

\begin{corollary}\label{cor:twists}
With this notation, the number of quadratic extensions $K(\sqrt d)$ of
$K$ of discriminant norm at most $X$ for which $C_d$ has a $K$-rational
point other than a Weierstrass point is $O(X/(\log X)^{\delta})$ for some
$\delta>0$. In particular, if $K=\Q$, the equation $dy^2=f(x)$ has no
rational solution with $y\ne0$ for $100\%$ of squarefree integers $d$,
ordered by $|d|$.
\end{corollary}

For example, the sextic of Clark and Watson~\cite[Example~8(a)]{CW18}
gives the twists
\[
  C_d\colon\quad dy^2=(x^2-2)(x^2-17)(x^2-34).
\]
Every $C_d$ has a Weierstrass point over every completion of $\Q$.
Indeed, $17$ is a square in $\Q_2$ and $2$ is a square in $\Q_{17}$.
At every other finite place, if $2$ and $17$ are both nonsquare units,
their product is a square. All six roots are real. None is rational,
and the two points at infinity are not Weierstrass points. By
Corollary~\ref{cor:twists}, $100\%$ of these twists fail the Hasse
principle.

Theorem~\ref{thm:main} also gives $X_0(N)(L)=X_0(N)(\Q)$ for
$100\%$ of quadratic fields $L$ when $N=37$ or $43$. Among the
curves $X_0(N)/\Q$ of genus at least two with infinitely many quadratic
points, these are the two levels missing from the lists in
\cite[Corollary~5]{KS25} and \cite[Corollary~1.6]{MT26}.
The curve $X_0(37)$ is both hyperelliptic and bielliptic, and
$X_0^+(37)$ has rank one. The map $X_0(43)\to X_0^+(43)$ has a
rational branch point (see~\cite[Remark~5.4]{MT26} for both levels).

\subsection{Background}

The projective line acquires new points over every proper finite extension.
For an elliptic curve $E/\Q$, the rank gained over a quadratic field
$\Q(\sqrt d)$ equals the rank over $\Q$ of the quadratic twist $E_d$.
The usual rank prediction associated with Goldfeld's
conjecture~\cite{Go79} is that half the twists have rank zero and
half have rank one.

In genus at least two, Harris and Silverman~\cite{HS91} showed
that a curve with infinitely many quadratic points is hyperelliptic
or bielliptic over $\Kbar$ (see also~\cite{AH91,VV26a}). More
precisely, Kadets and Vogt~\cite[Theorem~1.2(1)]{KV25} showed that
such a curve admits a morphism of degree~$2$ over $K$ to $\PP^1_K$
or to an elliptic curve of positive rank over $K$.

Mazur and Rubin~\cite[Theorem~1.3]{MR18} proved that if all geometric
endomorphisms of the Jacobian of $C$ are defined over $K$, then for a
set of primes $\ell$ of positive density and each $m\ge1$ there are
infinitely many cyclic extensions of degree $\ell^m$ over which $C$
is Diophantine-stable. In their conjecture, Khawaja and Siksek~\cite{KS25} asked for a
density statement in a fixed degree.

For quadratic twists of a fixed hyperelliptic curve one can ask for more precise estimates. Take
$K=\Q$ and $f\in\Z[x]$ squarefree of degree $2g+1$ or $2g+2$.
Stewart and Top~\cite[Theorem~2]{ST95} showed that $dy^2=f(x)$
has a rational solution with $y\ne0$ for
$\gg X^{1/(g+1)}/(\log X)^2$ squarefree integers $d$ with $|d|\le X$.
Granville~\cite{Gr07} conjectured that the number of such $d$ is
asymptotic to a constant times $X^{1/(g+1)}$, and proved the upper bound
$X^{1/(g-1)+o(1)}$ under the $abc$ conjecture. For $g\ge3$ this gives
a power saving for fields arising from fibres of the hyperelliptic
map above rational points of $\PP^1$. However, in genus $g=2$ the exponent is~$1$.

For $g\ge4$, all but finitely many quadratic points of $C_1$ lie
in rational fibres of this map. This follows from
Faltings~\cite[Theorem~1 and Example~4.5]{Fa91} and is stated
explicitly in Vojta~\cite[Corollary~0.5]{Vo92}.
Using this finiteness result and assuming $abc$, Khawaja and
Siksek~\cite[Theorem~5]{KS26} bound the number of
distinct absolute discriminants up to $X$ of quadratic fields giving a
new point on $C_1$ by $O_{f,\epsilon}(X^{1/(g-1)+\epsilon})$. Since
at most two quadratic fields have a given absolute discriminant, the
same estimate holds for fields. Their Theorem~5 also gives conditional
bounds for the number of distinct absolute discriminants of primitive
fields arising from certain covers of higher degree. In the quadratic
case their conditional power saving is stronger than our logarithmic
saving, where the results overlap. Theorem~\ref{thm:main} is unconditional
and applies to all curves of genus at least two over any number field.

One can also ask how many quadratic fields arise by specialisation of
a regular quadratic extension of $\Q(T)$. For a fixed positive even
number of branch points, K\"onig and Legrand~\cite[Question~1.1 and
Theorem~4.1]{KL21} proved that these fields have density zero, with
a logarithmic saving, for almost all quadratic covers ordered by
polynomial height. Corollary~\ref{cor:twists} gives this conclusion for
every such cover of genus at least two. Indeed, write the extension
as $\Q(T)(\sqrt{f(T)})$ with $f$ squarefree. A quadratic specialisation
at a finite $t\in\Q$ gives $f(t)=dy^2$ with $y\in\Q^\times$, and
infinity contributes at most one more field.

Smith~\cite[Theorem~3.8]{Sm26} bounded the number of rational points
on twists when $f\in\Q[x]$ has odd degree $2g+1\ge5$ and Galois group
$S_{2g+1}$.
Let $N$ be the odd part of the conductor of $C_1$ and fix a positive
integer $b$ coprime to $2N$. For almost all positive integers
$d\equiv b\pmod{8N}$, the curve $C_d$ has just the point at infinity
over $\Q$ if the Jacobian of $C_b$ has even $2$-Selmer rank, and at
most three rational points if this rank is odd. The latter bound still
allows a pair of points interchanged by the hyperelliptic involution.
Corollary~\ref{cor:twists} excludes such a pair for almost all
squarefree $d$, without any restriction on the Galois group.

For quadratic fields, Khawaja and Siksek~\cite[Theorem~4]{KS25}
considered curves $y^2=f(x)$ over $\Q$ with $f$ squarefree of even
degree $n$. Assuming that some element of $\Gal(f)$ fixes no root,
they proved their conjecture for $n\ge10$. For $n=8$ they assumed
in addition that the Jacobian $J$ is simple or $J(\Q)$ is finite,
and for $n=6$ that $J(\Q)$ is finite.
Mocanu and the second author~\cite[Theorems~1.3 and~1.4]{MT26}
treated curves of genus at least six admitting a map of degree two to an
elliptic curve over $\Q$, under the analogous hypothesis on the branch
points. Both arguments give a logarithmic saving (see also
\cite[Theorems~9 and~11 and \S4]{KS25}).

Outside a finite set, a prime can ramify in the residue field of a
point in a rational fibre only if its Frobenius fixes a branch point.
An element with no fixed point therefore excludes a set of primes of
positive density from the discriminants, by Chebotarev's theorem.
This argument breaks down if every Galois element fixes a branch
point. Suppose, for instance, that $e$ is a rational root of $f$,
and let $m$ be a product of distinct sufficiently large primes.
For each $p\mid m$ we have $f(e+m)\equiv mf'(e)\pmod{p^2}$, where
$f'(e)$ is a $p$-adic unit. Hence $v_p(f(e+m))=1$ and every prime
dividing $m$ ramifies in $\Q(\sqrt{f(e+m)})$. Other primes may
ramify as well.

\subsection{An example with rational branch points}\label{sec:example}

There are nevertheless restrictions on the \emph{full set} of
ramified primes. Consider the curve of genus three
\[
  C\colon\quad w^2=(t-1)(t-2)\cdots(t-8)
\]
over $\Q$. We count the fields arising from its fibres over rational
values of $t$. Write $t=x/y$ in lowest terms, with $t\notin \{1,\ldots,8\}$.
Since the degree is even, the two points above $t$ have field of
definition $L=\Q\bigl(\sqrt{\prod_i(x-iy)}\bigr)$. Different fibres
may give the same field. For instance, $t=0$ and $t=9$ both give
$\Q(\sqrt{70})$.

A prime $p>7$ divides at most one of the integers $x-iy$, and ramifies
in $L$ precisely when it divides one of them to an odd power. Write
\[
   x-iy=c_i\,d_i\,n_i^2\qquad(1\le i\le 8),
\]
where $d_i$ is the product of the primes $p>7$ dividing $x-iy$ to an
odd power, $n_i$ is an integer and $c_i$ is a squarefree divisor of
$210$, possibly negative. Then $d=d_1\cdots d_8$ is the product of the primes
$p>7$ ramified in $L$, so $d$ divides the discriminant of $L$.
Since $L=\Q(\sqrt{d\prod_i c_i})$, each $d$ gives only boundedly
many fields. It suffices to count the possible $d\le X$. Readers familiar with two-cover descent on
hyperelliptic curves~\cite{BS09} might recognise such factorisations.

If $p\mid d_i$ we give $p$ the \emph{label} $i$. For $j\ne i$ we
have $x-jy\equiv(i-j)y\pmod p$, with $p\nmid y$. Multiplying two
such congruences eliminates $y$ up to squares and gives
\begin{equation}\label{eq:intro}
  \leg{c_jd_j\,c_kd_k}{p}=\leg{(i-j)(i-k)}{p}
\qquad(j,k\ne i,\ j\ne k).
\end{equation}
For each $i$ fix $k\ne i$. Once the $c_i$ are fixed this gives six
conditions at $p$, one for each $j\ne i,k$. The indicator of each
equality is $(1+\chi)/2$, where $\chi$ is the product of the two signs.
We count each $d$ once for every labelling satisfying these conditions.
Choosing $1$ from each numerator and summing over the eight labels
gives the constant term $8/2^6=1/8$ at each prime dividing $d$. For $2g+2$
rational branch points the same calculation gives $(2g+2)/2^{2g}$,
which is less than $1$ precisely when $g\ge2$.

What happens to the other terms? The conditions at different
primes need not be independent. For instance, at $t=189$ the first
two factors are $4\cdot47$ and $11\cdot17$. Take $k=3$. The
condition at $17$ with $j=1$ involves $(47/17)$, and that at $47$
with $j=2$ involves $(17/47)$. Since $17\equiv1\pmod4$, the two
symbols are equal by quadratic reciprocity and their product is $1$.

For an upper bound we can drop some conditions. Call a prime
\emph{large} if it exceeds a suitable threshold depending on $X$.
Suppose each $d_i$ has a large prime factor. We \emph{reserve} the
least such factor $q_i$ and impose no conditions there. At a remaining
prime $p\mid d_i$, each $d_j$ with $j\ne i,k$ occurs in just one
of the six conditions. Every nonconstant term at $p$ therefore
contains a symbol $(q_j/p)$ for some $j$. The reverse symbol
$(p/q_j)$ is absent since $q_j$ is reserved.
Thus $p$ and $q_j$ are \emph{linked} in the terminology of
Heath-Brown~\cite[p.~178]{HB93}.

Summing over $p$ and $q_j$ gives cancellation if they are sufficiently
far apart in size. We omit the conditions at small primes and at those
too close in size to a reserved prime. Lemma~\ref{lem:typical} bounds
the cost. Such pairs of variables occur in the work of
Heath-Brown~\cite{HB94} on Selmer groups and of Fouvry and
Kl\"uners~\cite{FK07} on $4$-ranks of quadratic class groups.

Now suppose that just $s$ of the $d_i$ have a large prime factor.
If $3\le s<8$, take $k$ outside these $s$ indices. At a large
$p\mid d_i$ keep only the $s-1$ conditions with $j\ne i$ among
these indices. The constant term is $s/2^{s-1}<1$, and we reserve
a prime for each of the $s$ indices as before.
For a similar expansion with three squarefree factors, see
Browning and Chan~\cite[(7.6)--(7.7)]{BC25}.

If $s\le2$, take distinct $j,k$ for which neither $d_j$ nor $d_k$
has a large prime factor. At every large $p\mid d_i$ the ratio
$(t-j)/(t-k)$ reduces to $(i-j)/(i-k)$. It is therefore a local square
above $p$ in $M'=\Q(\sqrt{-1},\sqrt2,\sqrt3,\sqrt5,\sqrt7)$.
Outside $2,3,5,7$ its valuation can be odd only at primes above small
prime factors of $d$. If any such ratio is a nonsquare in $M'$,
Lemma~\ref{lem:avoid} bounds the number of possible $d$, uniformly
as the ratio varies. If all the ratios are squares in $M'$, taking
square roots of four distinct ratios with a common denominator gives a
point on one of finitely many curves of genus five. Faltings's theorem
then leaves only finitely many $t$.

\subsection{The general case}

A new point and its conjugate give a $K$-point of the symmetric
square $C^{(2)}$. If $g\ge3$, Faltings's theorem~\cite{Fa94} applied
to the image of the Abel--Jacobi map confines these pairs to a
proper closed subset.
Each irreducible curve containing infinitely many such pairs has
normalisation $\PP^1$ or an elliptic curve. Ordering the two points
gives a double cover of this normalisation
(Section~\ref{sec:reduction}). On an elliptic base, two pullbacks by
multiplication by $2$ provide analogues of the factors $x-iy$.

For conjugate branch points we take products over Frobenius orbits
and compute the residue symbols in the decomposition field. If the
reserved prime is the larger of the two, we express the symbol
using a ray class character evaluated at a prime above it. This
character need not be quadratic.

Every curve of genus two is hyperelliptic, and its effective
canonical divisors are precisely the fibres of the hyperelliptic
map $C\to\PP^1$. The difficulty lies with the remaining pairs.
Indeed, $C^{(2)}$ is the blow-up of the Jacobian $J$ at the origin,
and $J(K)$ may be Zariski dense. Pulling back $C^{(2)}\to J$ by
a translate of multiplication by $2$ gives the blow-up of $J$ at
the sixteen preimages of the origin. The double cover induced by
$C\times C\to C^{(2)}$ is branched along the strict transforms of
sixteen translates of a theta divisor. On $J$, each of these sixteen translates passes through exactly
six of the centres of the blow-up, and each centre lies on exactly
six of the translates. This is Kummer's
$(16_6)$-configuration (Section~\ref{sec:config}).
A label now specifies a branch curve. The local square class of a
function may depend on the point of reduction on that curve. A
second pullback removes this dependence for the functions we use
(Lemma~\ref{lem:sign}).

The sixteen labels form an affine space of dimension four over $\F_2$.
When the labels at large ramified primes, together with their
Galois conjugates, span this affine space, our character sum
estimates give the required logarithmic saving in the count
of quadratic fields.

Otherwise, there is an affine hyperplane containing none of these
labels. We show that the eight theta translates indexed by this
hyperplane can be grouped into four pairs such that the four
resulting divisors belong to a single one-dimensional linear
system, or \emph{pencil}, on $J$ (Lemma~\ref{lem:pencil}).
This pencil defines a rational map $\phi\colon J\dashrightarrow\PP^1$,
and the analogue of $(t-j)/(t-k)$ takes the form $\rho\circ\phi$,
where $\rho$ is a rational function on $\PP^1$ with two simple
zeros and two simple poles. By Lemma~\ref{lem:avoid}, it remains
to consider those $Q\in J(K)$ for which $\rho(\phi(Q))$ is a
square in a fixed number field. For such $Q$, the point $\phi(Q)$
lifts to a point $e$ on the double cover $E\to\PP^1$ defined by
$u^2=\rho(t)$, which has genus one. The pairs $(Q,e)$ lie on a
surface in $J\times E$ whose projection to $J$ is ramified and
generically of degree two. Thus the surface cannot be a translate
of an abelian subvariety. By Faltings's theorem, these pairs are
not Zariski dense in the surface. It follows that the corresponding
divisors lie in a proper closed subset of $C^{(2)}$.

After reading Proposition~\ref{prop:count} and Lemma~\ref{lem:avoid},
one can go straight to their applications in Sections~\ref{sec:covers}
and~\ref{sec:surface}.

Our proof of Theorem~\ref{thm:main} is ineffective and we have not tried to optimise $\delta$ in this work.

\section{Quadratic points and double covers}\label{sec:reduction}

Throughout, curves are smooth, projective and geometrically integral
unless otherwise specified. The implied constants may depend on the
fixed data, such as the curve or the number field we work over. We write $\delta$ for a positive constant which may change
from one estimate to the next. We also write $S$ for a finite set of primes
of $K$ containing those above $2$. We shall enlarge $S$ several times, always independently of $X$,
the quadratic extension $L/K$ and the choice of the new point
$P\in C(L)\setminus C(K)$. When a construction involves finitely
many choices, we include the exceptional primes for all of them
at once.

\subsection{From fields to ideals}\label{sec:ideals}
For a number field $F$ containing $K$ we write $F(S,2)$ for the group of
classes $a\in F^\times/F^{\times2}$ such that $v_{\fp}(a)$ is even for
every prime $\fp$ of $F$ not lying above $S$. This group is finite,
because the class group of $F$ is finite and its group of $S$-units is
finitely generated.

For a quadratic extension $L=K(\sqrt a)$ put
\[
  \fa_L=\prod_{\substack{\fp\notin S\\ \fp\ \mathrm{ramified\ in}\ L}}\fp
       =\prod_{\substack{\fp\notin S\\ v_\fp(a)\ \mathrm{odd}}}\fp .
\]
The number of quadratic extensions giving rise to a given ideal
is bounded in terms of $K$ and $S$.
Indeed, if $L'=K(\sqrt{a'})$ and $\fa_{L'}=\fa_L$, then $a'/a$
represents a class in $K(S,2)$. Thus
\begin{equation}\label{eq:fibres}
 \#\{L/K:[L:K]=2,\ \fa_L=\fa\}\le\#K(S,2).
\end{equation}
Moreover,
\[
  \Nm\fa_L\le\Nm\fd_{L/K}\ll_{K,S}\Nm\fa_L .
\]
Since $S$ contains all primes above $2$, any ramification
outside $S$ is tame. Thus a prime $\fp\notin S$ occurs in
$\fd_{L/K}$ with exponent $1$ if it ramifies in $L/K$ and
with exponent $0$ otherwise. The exponents at the primes in $S$ are bounded
since each completion admits only finitely many quadratic extensions.

Thus counts of fields and of ideals $\fa_L$ differ by at most a
bounded factor after a constant rescaling of $X$. We now estimate
the denominator in Corollary~\ref{cor:families}. The next lemma is a consequence of
\cite[Theorem~2]{BSW26} with $n=2$. We include a short
direct proof using ray classes.

\begin{lemma}\label{lem:families}
Let $\cL$ be a family of quadratic extensions of $K$ as in
Corollary~\ref{cor:families}. Then
$\#\{L\in\cL:\Nm\fd_{L/K}\le X\}\asymp X$ for all sufficiently large $X$.
\end{lemma}

\begin{proof}
The upper bound follows from \eqref{eq:fibres} and the bound $O_K(X)$
for the number of integral ideals of norm at most $X$. For the lower
bound, use weak approximation and clear denominators by a square to
choose $0\ne a_0\in\cO_K$ with
$K_v[x]/(x^2-a_0)\cong\Lambda_v$ for $v\in\Sigma$. Take a modulus
$\fm$ divisible by all real places, the finite places of $\Sigma$
and all primes dividing $2a_0$. Choose the exponents large enough
that every totally positive $b\equiv1\pmod{\fm}$ is a square in
each $K_v$ with $v\in\Sigma$.

Take a squarefree integral ideal in the trivial ray class, other than
the unit ideal, and choose a totally positive generator $b\equiv1\pmod\fm$.
Then $K(\sqrt{a_0b})$ belongs to $\cL$. Its ramified primes outside
$\fm$ are precisely the prime factors of $(b)$, so distinct ideals
give distinct fields. Its discriminant divides $(4a_0b)$.

By \cite[Chapter~VI, \S3, Theorem~3]{La94}, the number of integral
ideals of norm at most $Z$ in each ray class is asymptotic to
$c_\fm Z$ with the same $c_\fm>0$. By M\"obius inversion, the indicator of squarefreeness of $\fa$
is $\sum_{\fb^2\mid\fa}\mu(\fb)$. Writing $\fa=\fb^2\fc$, we see
that the number of squarefree ideals of norm at most $Z$ in the
trivial ray class is
\[
 \sum_{\substack{\Nm\fb\le\sqrt Z\\(\fb,\fm)=1}}
 \mu(\fb)\,
 \#\{\fc:\Nm\fc\le Z/(\Nm\fb)^2,\ [\fc]=[\fb]^{-2}\},
\]
where brackets denote ray classes modulo $\fm$. For each fixed
$\fb$ the inner count is asymptotic to $c_\fm Z/(\Nm\fb)^2$.
Hence the above sum is asymptotic to
\[
  c_\fm Z\prod_{\fp\nmid\fm}\bigl(1-(\Nm\fp)^{-2}\bigr).
\]
Indeed, the contribution from $\Nm\fb>B$ is
$\ll Z\sum_{\Nm\fb>B}(\Nm\fb)^{-2}$ and the product is positive.
Now take $Z=X/\Nm(4a_0)$.
\end{proof}

\subsection{The symmetric square}\label{sec:sym}
Let $P$ be a new point over a quadratic extension $L/K$ and let $P'$
be its conjugate. The divisor $P+P'$ is a point of $C^{(2)}(K)$ off
the diagonal. We recover $L$ by ordering the two points. Indeed, the
two orderings $(P,P')$ and $(P',P)$ are conjugate over $K$, so the
fibre of
\[
    C\times C\longrightarrow C^{(2)},\qquad (P_1,P_2)\longmapsto P_1+P_2
\]
above $P+P'$ is $\operatorname{Spec}L$.

Theorem~\ref{thm:main} follows from the next two propositions, proved
in Sections~\ref{sec:covers} and~\ref{sec:surface}.

\begin{proposition}\label{prop:covers}
Let $D\to B$ be a morphism of degree $2$ between curves over $K$, where
$D$ has genus at least $2$ and $B$ is either $\PP^1$ or an elliptic curve.
There exists $\delta>0$ such that the number of quadratic extensions
$L/K$ with $\Nm\fd_{L/K}\le X$ which occur as the residue field of a point
of $D$ lying above a point of $B(K)$ is $O(X/(\log X)^{\delta})$.
\end{proposition}

Recall that an effective divisor on $C$ is canonical if it is
the divisor of zeros of a nonzero regular differential on $C$.
In genus two, these divisors are precisely the fibres of the
hyperelliptic map $C\to\PP^1$.

\begin{proposition}\label{prop:genus2}
Suppose that $C$ has genus $2$. There exists $\delta>0$ such that the
number of quadratic extensions $L/K$ with $\Nm\fd_{L/K}\le X$ for which
$C$ has a new point $P\in C(L)$ such that the divisor $P+P'$ is not
canonical is $O(X/(\log X)^{\delta})$.
\end{proposition}

If the divisors $P+P'$ lie on a fixed curve in $C^{(2)}$, ordering
the two points gives a double cover of that curve. This observation
allows us to apply Proposition~\ref{prop:covers} as follows.

\begin{corollary}\label{cor:proper}
Let $Z$ be a proper closed subset of $C^{(2)}_{\Kbar}$. There exists
$\delta>0$ such that the number of quadratic extensions $L/K$ with
$\Nm\fd_{L/K}\le X$ for which $C$ has a new point $P\in C(L)$ with
$P+P'\in Z$ is $O(X/(\log X)^{\delta})$.
\end{corollary}

\begin{proof}
We may assume that $Z$ is an irreducible curve which contains infinitely
many of the points $P+P'$ in question. Then $Z$ is defined over $K$, since
otherwise all these points would lie in the intersection of $Z$ with one
of its conjugates, which is finite. Discard the finitely many divisors at
singular points of $Z$ and let $B$ be its normalisation. Then $B(K)$
is infinite, so by Faltings's theorem $B$ has genus zero or one.
Since $B$ has a $K$-point, it is isomorphic to $\PP^1$ or is an
elliptic curve.

Let $B^\circ$ be the inverse image of the smooth locus of $Z$ off
the diagonal. Pulling back $C\times C\to C^{(2)}$ gives an \'etale
double cover $D^\circ\to B^\circ$ with fibre $\operatorname{Spec}L$
at the point corresponding to $P+P'$. If $D^\circ$ is geometrically
disconnected, its two geometric components map isomorphically to
$B^\circ_{\Kbar}$. The action of $\Gal(\Kbar/K)$ on each rational
fibre is therefore its action on the two components. This gives
at most one quadratic field.

Otherwise let $D$ be the smooth projective completion of $D^\circ$.
The double cover extends to $D\to B$, and the two projections to $C$
extend to morphisms $D\to C$. At least one is nonconstant since
$P+P'$ varies on $Z$. By Riemann--Hurwitz, $D$ has genus at least
$g\ge2$. Apply Proposition~\ref{prop:covers}.
\end{proof}

\begin{proof}[Proof of Theorem~\ref{thm:main}, assuming
Propositions~\ref{prop:covers} and~\ref{prop:genus2}]
Suppose first that $g\ge3$. We may assume that $C^{(2)}(K)$ contains a
point $D_0$. Let $J$ be the Jacobian of $C$ and let $W_2\subset J$ be the
image of $C^{(2)}$ under the Abel--Jacobi map $D\mapsto[D-D_0]$. For any two
geometric points $P,Q$ of $C$ the class $[P-Q]$ is a difference of
points of $W_2$, as we see by adding a common point to $P$ and $Q$.
These differences generate $J$. Thus $W_2$ cannot be a translate of
an abelian subvariety, since $\dim W_2\le2<g$.

By Faltings's theorem on subvarieties of abelian varieties~\cite{Fa94}
(see \cite[Theorem~19]{KS24}
for the form used here), the set $W_2(K)$ is contained in a finite union
of translates of abelian subvarieties of $J$ which lie in $W_2$. These
are proper closed subsets of $W_2$, so $C^{(2)}(K)$ is contained in a
proper closed subset of $C^{(2)}$, and Corollary~\ref{cor:proper} applies.

Now suppose that $g=2$. The effective canonical divisors form a pencil
$|K_C|\simeq\PP^1$ in $C^{(2)}$. Apply Corollary~\ref{cor:proper} to
this pencil and Proposition~\ref{prop:genus2} to the remaining divisors.
\end{proof}

\begin{proof}[Proof of Corollaries~\ref{cor:families}
and~\ref{cor:twists}]
The first corollary follows from Theorem~\ref{thm:main} and
Lemma~\ref{lem:families}. For the second, let $d\in K^\times$ be a
nonsquare and let $Q$ be a $K$-rational point of $C_d$ which is not a
Weierstrass point. The map $(x,y)\mapsto(x,y\sqrt d)$ extends to an
isomorphism $C_d\to C_1$ over $K(\sqrt d)$. The image of $Q$ and
its conjugate are interchanged by the hyperelliptic involution.
They are distinct since $Q$ is not a Weierstrass point. Thus $C_1$
acquires a new point over $K(\sqrt d)$, and we may apply
Theorem~\ref{thm:main}. The last assertion follows
because for squarefree $d\ne1$, the absolute discriminant of
$\Q(\sqrt d)$ is $|d|$ or $4|d|$.
\end{proof}

\Needspace{10\baselineskip}
\section{Ideals with labelled prime factors}\label{sec:labels}

In the example of Section~\ref{sec:example}, the label of a ramified
prime $p>7$ tells us which factor $x-iy$ has odd valuation at $p$.
It also tells us the quadratic residue symbols of certain products
of the other factors. We shall use these two properties separately.
The first determines the products up to squares and finitely many
constants. The second restricts the prime factors of the discriminant.

\subsection{Labels}\label{sec:labelsdef}
Let $M/K$ be a finite Galois extension with group $G$, and let $I$ be
a finite $G$-set. We call the elements of $I$ \emph{labels}. In our applications
they correspond to branch points or, in Section~\ref{sec:surface}, to
branch curves. Include in $S$ all primes ramified in $M/K$. For each
prime $\ft\notin S$ of $K$ fix a prime $\fP_\ft$ of $M$ above it, and
write $\sigma_\ft\in G$ for the corresponding Frobenius element.
For a $G$-set $A$ write $A^\sigma$ for the set of elements fixed by
$\sigma\in G$.

\begin{definition}\label{def:labelled}
Let $\fa$ be a squarefree integral ideal of $K$ prime to $S$. A
\emph{labelling} $\lambda$ of $\fa$ assigns to each prime factor $\ft$ a label
$\lambda_\ft\in I^{\sigma_\ft}$. At the prime $g\fP_\ft$ of $M$ the label
is $g\,\lambda_\ft$. This is well defined since $\sigma_\ft$ generates the
decomposition group of $\fP_\ft$.
\end{definition}

For a large real number $X$ put
\[
           u=\log\log X,\qquad Y=\exp(u^4).
\]
Call a prime of $K$ \emph{large} if its norm exceeds $Y$, and
\emph{small} otherwise. Given a labelling of $\fa$, let $A$ be the
union of the $G$-orbits of $\lambda_\ft$ for the large primes $\ft\mid\fa$.
We call the labels in $A$ \emph{active} and the others \emph{inactive}.
In particular, a label is inactive if it occurs only above small
prime factors, or does not occur at all.

\subsection{Local square conditions}\label{sec:tests}
Consider again the octic of Section~\ref{sec:example}, with all eight
labels active. Fix a label $\alpha$ and an index $k\ne\alpha$. For
each $j\ne\alpha,k$ put
\[
                 z_j=(x-jy)(x-ky).
\]
A prime $p>7$ divides $z_j$ to an odd power precisely when it divides $d$
and has label $j$ or $k$. At
each prime $p$ with label $\alpha$, \eqref{eq:intro} prescribes the
Legendre symbol $(z_j/p)$. The same six integers $z_j$
work at all these primes. To express the parity condition we use the
six indicator functions of the sets $\{j,k\}$. They are linearly
independent over $\F_2$, since $j$ occurs in just one of these sets.

When the labels are permuted by $G$, we must specify the field in
which we test for squares. Let $\sigma\in G$ and put
$F=M^{\langle\sigma\rangle}$. For $\fp\notin S$ with $\sigma_\fp=\sigma$,
$F$ is the decomposition field of $\fP_\fp$. Thus $\fl=\fP_\fp\cap F$
has completion $F_\fl=K_\fp$. For $z\in F^\times$ of even valuation at
$\fl$ write
\[
 \sgn z\fl=
 \begin{cases}
  +1&\text{if $z$ is a square in $F_\fl$,}\\
  -1&\text{otherwise.}
 \end{cases}
\]
This is the quadratic residue symbol of the unit left after removing
an even power of a uniformiser. In particular it is multiplicative.
Passing to $M_{\fP_\fp}$ preserves valuations, but if $\sigma$ has
even order every unit of $F_\fl$ becomes a square there.

\begin{definition}\label{def:tests}
Fix a nonempty $G$-stable subset $A\subseteq I$. A \emph{system of
tests} for $A$ consists of the following data for each $\sigma\in G$
and each $\alpha\in A^\sigma$.
\begin{itemize}
\item[(a)] We are given $d=d_{\sigma,\alpha}\ge0$ functions
$v_1,\ldots,v_d\colon I\to\F_2$. Each is invariant under $\sigma$
and vanishes at $\alpha$. Their restrictions to $A$ are linearly
independent.
\item[(b)] For every $\fp\notin S$ with $\sigma_\fp=\sigma$ we are
given a set of allowed sign vectors
$\cE_{\fp,\alpha}\subseteq\{\pm1\}^d$, of cardinality at most
$e=e_{\sigma,\alpha}$, where $e\ge1$ is a fixed integer.
\end{itemize}
A labelled ideal $\fa$ with active set $A$ \emph{passes the tests} if
for each pair $(\sigma,\alpha)$ there exist
$z_1,\ldots,z_d\in F^\times$, with $F=M^{\langle\sigma\rangle}$,
satisfying both conditions below.
\begin{itemize}
\item[(i)] For every $j$, every prime $\ft\notin S$ of $K$ and every
$g\in G$,
\begin{equation}\label{eq:parity}
 v_{g\fP_\ft}(z_j)\equiv
 \begin{cases} v_j(g\,\lambda_\ft) &\text{if }\ft\mid\fa,\\
               0&\text{if }\ft\nmid\fa
 \end{cases}
 \pmod 2 .
\end{equation}
\item[(ii)] At every large $\fp\mid\fa$ with $\sigma_\fp=\sigma$
and $\lambda_\fp=\alpha$ we have
\[
       \bigl(\sgn{z_1}\fl,\ldots,\sgn{z_d}\fl\bigr)
          \in\cE_{\fp,\alpha},\qquad \fl=\fP_\fp\cap F .
\]
\end{itemize}
\end{definition}

The $z_j$ may depend on the labelled ideal and on $(\sigma,\alpha)$,
but must work simultaneously at all the indicated primes. Their
valuations at $\fl$ are even by (i), since $v_j(\alpha)=0$ and $M/F$
is unramified at $\fl$. If $d=0$ the sign vector is empty.

For a given prime $\fp$ and label $\alpha$ at most $e_{\sigma,\alpha}$ of the
$2^{d_{\sigma,\alpha}}$ sign vectors are allowed. In the octic example
there is just one vector for each of the eight labels, giving the
sum $8/2^6$. The following proposition, proved in
Section~\ref{sec:characters}, makes this calculation precise without
any assumption of independence between primes.

\begin{proposition}\label{prop:count}
Suppose that $A$ and the system of tests in
Definition~\ref{def:tests} satisfy
\begin{equation}\label{eq:weight}
   \sum_{\alpha\in A^\sigma}
      \frac{e_{\sigma,\alpha}}{2^{d_{\sigma,\alpha}}}\le1
   \quad(\sigma\in G),\qquad
   \text{with strict inequality for }\sigma=1 .
\end{equation}
Then for some $\delta>0$ there are $O(X/(\log X)^\delta)$ squarefree
integral ideals $\fa$ of $K$ prime to $S$ and of norm at most $X$
which admit a labelling with active set $A$ passing the tests.
\end{proposition}

When too few labels are active, \eqref{eq:weight} can fail. In this
case we shall use the inactive labels to construct an element $z$
which is a square locally above the large prime factors of $\fa$.
The next lemma gives the required bound whenever $z$ is a nonsquare
in that field.

\begin{lemma}\label{lem:avoid}
Let $M'/K$ be a finite Galois extension. Consider the squarefree ideals $\fa$
of $\cO_K$ with $\Nm\fa\le X$ for which some nonsquare $z\in M'^\times$
satisfies the following conditions.
\begin{itemize}
\item[(i)] If $v_\fP(z)$ is odd, then $\fP$ lies above a prime in $S$
or above a small prime factor of $\fa$.
\item[(ii)] If a large prime factor $\fp$ of $\fa$ splits completely
in $M'$, then $z$ is a square in $M'_\fP$ for every $\fP$ above $\fp$.
\end{itemize}
There are $O(X/(\log X)^\delta)$ such ideals for some $\delta>0$.
\end{lemma}

\subsection{Character sums and sieve estimates}\label{sec:estimates}
In Lemma~\ref{lem:avoid} the field
$M'(\sqrt z)$ can vary with $\fa$. For this reason we shall need a bound for
$L(s,\chi)$ uniform in the modulus. We shall also use the character
sum estimate below in Section~\ref{sec:characters}. For primitive nonprincipal characters in degree $n>1$, differencing
Landau's estimate~\cite[p.~479, (1)]{Lan18} gives a stronger bound.

\begin{lemma}\label{lem:lattice}
Let $F$ be a number field of degree $n$ and let $m\ge1$ be an integer. Let
$\chi$ be a nonprincipal character of a ray class group of $F$ whose
modulus has finite part dividing $m\cO_F$, extended by zero to the
integral ideals which are not prime to the modulus. Then, for all
$P\ge m^n$ and every interval $\mathcal J\subset[P,2P]$,
\[
   \sum_{\Nm\fn\in\mathcal J}\chi(\fn)\;\ll_F\; m\,P^{1-1/n}.
\]
Moreover, $|L(s,\chi)|\ll_F\log(2m)$ for all real $s>1$.
\end{lemma}

\begin{proof}
We work in one ordinary ideal class at a time. Let $\fm_0$ be the
finite part of the modulus. Fix integral representatives of the
ordinary ideal classes, and let $\fc$ represent the inverse of the
class under consideration. For each ideal $\fn$ in this class write
$\fn\fc=(z)$, so $z\in\fc$ is determined up to a unit and
$\Nm\fn=|N_{F/\Q}(z)|/\Nm\fc$. The representative $\fc$ need not be
prime to the modulus. For fixed $\fc$, the value of $\chi(\fn)$ depends only on the residue
$\rho$ of $z$ modulo $m\fc$ and its signs $\varepsilon$ at the real
places. Indeed, if $0\ne z'\equiv z\pmod{m\fc}$, then $(z')\fc^{-1}$
and $\fn$ are either both prime to $\fm_0$ or neither is.
In the first case $z'/z\equiv1\pmod{\fm_0}$, since
$v_\fp(z)=v_\fp(\fc)$ for all $\fp\mid\fm_0$, and $z'/z$ is totally
positive if the signs agree. In the second case both character values
are zero.

Let $\mathcal D\subset F\otimes_{\Q}\mathbb R$ be the cone obtained
from a half-open fundamental parallelepiped for the logarithmic unit
lattice as in \cite[Chapter~VI, \S\S2--3]{La94}. It is stable under
changes of sign, and each nonzero principal ideal has exactly $w$
generators in it, where $w$ is the number of roots of unity in~$F$.
For a choice $\varepsilon$ of
signs at the real places, let $\mathcal D_\varepsilon$ be the
set of $x\in\mathcal D$ with signs $\varepsilon$ and
$|N(x)|/\Nm\fc\in\mathcal J$. On rescaling by $P^{-1/n}$ we obtain
a bounded region whose boundary is covered by $O_F(1)$ Lipschitz
images of the $(n-1)$-dimensional unit cube, uniformly in $\mathcal J$.
Indeed, we may parametrise the region by the rescaled absolute norm,
a point of the fixed logarithmic parallelepiped and the arguments of
the complex coordinates. The norm ranges over a subinterval of
$[\Nm\fc,2\Nm\fc]$, so the derivatives of these parametrisations
are bounded independently of $\mathcal J$.

Tile the space by half-open fundamental cells of $m\fc$. Each cell
contains one point of each residue class modulo $m\fc$, so only the
cells meeting the boundary contribute to the error. Since $P^{1/n}\ge m$,
the number of $z\in\mathcal D_\varepsilon$ in a given residue class
$\rho$ is
\[
   \frac{\vol\mathcal D_\varepsilon}{m^n\operatorname{covol}(\fc)}
   +O_F\bigl((P^{1/n}/m)^{n-1}\bigr).
\]
In each sign sector, dilation by $t^{1/n}$ shows that the volume up
to absolute norm $t$ is proportional to $t$. Hence
$\vol\mathcal D_\varepsilon$ is proportional to $|\mathcal J|$.
Weighting by $\chi(\fn)$, summing over the $m^n$
residue classes, the signs and the ordinary ideal classes, and
dividing by $w$, we obtain
\[
  \sum_{\Nm\fn\in\mathcal J}\chi(\fn)
     = c_{\chi,m}|\mathcal J|+O_F(mP^{1-1/n}).
\]
To determine $c_{\chi,m}$, fix $m$ and $\chi$ and take
$\mathcal J=(P,2P]$. By \cite[Chapter~VI, \S3, Theorem~3]{La94},
the ray classes have the same leading term. Since $\chi$ is
nonprincipal, the sum is $o(P)$ as $P\to\infty$.
Thus $c_{\chi,m}=0$, leaving the uniform error term above.

In the series for $L(s,\chi)$, the ideals with $\Nm\fn\le m^n$
contribute $O_F(\log(2m))$. By the bound just proved and partial
summation, those with $2^km^n<\Nm\fn\le2^{k+1}m^n$ contribute
$O_F(2^{-k/n})$ for each $k\ge0$. Summing over $k$ proves the
second assertion.
\end{proof}

We record the following two sieve bounds.

\begin{lemma}\label{lem:sieve}
Let $Z\ge3$.
\begin{itemize}
\item[(i)] Let $w$ be a multiplicative function on the ideals of
$\cO_K$ which is supported on squarefree ideals and satisfies
$0\le w(\fp)\le1$ for all primes~$\fp$. Then
\[
 \sum_{\Nm\fn\le Z}w(\fn)\;\ll_K\;
   \frac{Z}{\log Z}\exp\Bigl(\sum_{\Nm\fp\le Z}\frac{w(\fp)}{\Nm\fp}\Bigr).
\]
\item[(ii)] Let $\mathcal P$ be a set of primes of $K$ and put
$\Lambda=\sum_{\fp\in\mathcal P,\ \Nm\fp\le Z}1/\Nm\fp$. For every integer
$j\ge0$, the number of ideals of norm at most $Z$ with at least $j$
distinct prime factors in $\mathcal P$ is $\ll_K Z\Lambda^j/j!$.
\end{itemize}
\end{lemma}

\begin{proof}
(i) Writing $\fn=\fm\fp$ and using $w(\fn)\le w(\fm)$, we find
\[
 \sum_{\Nm\fn\le Z}w(\fn)\log\Nm\fn
 \le\sum_{\Nm\fm\le Z}w(\fm)\sum_{\Nm\fp\le Z/\Nm\fm}\log\Nm\fp
 \ll_K Z\sum_{\Nm\fm\le Z}\frac{w(\fm)}{\Nm\fm}
 \le Z\prod_{\Nm\fp\le Z}\Bigl(1+\frac{w(\fp)}{\Nm\fp}\Bigr),
\]
by Chebyshev's estimate. For $\Nm\fn>\sqrt Z$ divide by
$\tfrac12\log Z$. The remaining ideals contribute $O_K(\sqrt Z)$.

(ii) Sum the bound $O_K(Z/\Nm\fm)$ for multiples of $\fm$ over products
of $j$ distinct primes in $\mathcal P$ of norm at most $Z$. The sum
of $1/\Nm\fm$ over these products is at most $\Lambda^j/j!$.
\end{proof}

We shall use Lemma~\ref{lem:sieve} together with Mertens's
second theorem for number fields \cite[\S1]{GL22},
\[
  \sum_{\Nm\fp\le Z}\frac{1}{\Nm\fp}
  =\log\log Z+O_K(1).
\] For instance, taking for
$\mathcal P$ the set of all primes and $j=\lceil u^2\rceil$ in (ii), we
obtain
\begin{equation}\label{eq:fewprimes}
    \#\{\fa:\Nm\fa\le X,\ \omega(\fa)>u^2\}\ll Xe^{-u},
\end{equation}
where $\omega(\fa)$ denotes the number of distinct prime factors of $\fa$.

\Needspace{10\baselineskip}
\begin{proof}[Proof of Lemma~\ref{lem:avoid}]
By \eqref{eq:fewprimes} we may restrict to ideals $\fa$ with at most
$u^2$ prime factors. Write $\fa=\fb\fa'$, where $\fb$ is the product of
the small prime factors of $\fa$, so that $\log\Nm\fb\le u^6$, and put
$Z=X/\Nm\fb$ and $n'=[M':K]$. If $z$ is as in the statement, then by (i)
its class modulo squares has even valuation outside the primes above $S$
and above $\fb$. There are at most $n'\omega(\fb)$ primes above $\fb$.
Once the valuation parities at these primes have been prescribed,
the class is determined up to $M'(S,2)$. Thus there are
$\ll 2^{n'\omega(\fb)}$ possible square classes.

Fix $\fb$ and one of these square classes $z$ other than the trivial
class. Let $\chi$ be the ray class character attached to the quadratic
extension $M'(\sqrt z)/M'$.
Its finite conductor is the relative discriminant
\cite[Chapter~V, Theorems~3.5 and~3.27]{MiCFT}.
Let $\mathcal P_z$ be the set of primes $\fp$ of $K$ which split
completely in $M'$ and satisfy $\chi(\fP)=-1$ for at least one prime $\fP$
of $M'$ above $\fp$. By (ii), no large prime factor of $\fa$ belongs to
$\mathcal P_z$. We claim that, uniformly in $\fb$ and $z$,
\begin{equation}\label{eq:excluded}
  \sum_{\substack{\fp\in\mathcal P_z\\ Y<\Nm\fp\le Z}}\frac1{\Nm\fp}
  \;\ge\;\frac{u}{2n'}-O(\log u).
\end{equation}
Assuming \eqref{eq:excluded}, take $w(\fp)=0$ for the primes in
this sum and $w(\fp)=1$ otherwise in Lemma~\ref{lem:sieve}(i).
Mertens's theorem then gives
$\ll Z\exp(-u/(2n')+O(\log u))$ possibilities for $\fa'$. The cost
of summing over the square classes and the small prime factors is
bounded by
\[
 \sum_{\fb}\frac{2^{n'\omega(\fb)}}{\Nm\fb}
 \le\prod_{\Nm\fp\le Y}\Bigl(1+\frac{2^{n'}}{\Nm\fp}\Bigr)
 =\exp(O(\log u)).
\]
Hence the number of ideals under consideration is
$\ll X\exp(-u/(2n')+O(\log u))$, as required.

It remains to prove \eqref{eq:excluded}. The quadratic extension is
unramified at finite primes away from $S$ and $\fb$, and is at most
tamely ramified at odd primes. At a dyadic prime $\fP$, the conductor
exponent is at most $2v_\fP(2)+1$, since all units congruent to $1$
modulo this power of $\fP$ are squares by Hensel's lemma.
Thus the finite conductor divides $m\cO_{M'}$ with
$\log m\ll1+\log\Nm\fb\ll u^6$. Put $s=1+1/\log Z$.
Lemma~\ref{lem:lattice} gives
$\log L(s,\chi)\le\log\log(2m)+O(1)=O(\log u)$, while
$\log\zeta_{M'}(s)=\log\log Z+O(1)=u+O(1)$. Comparing Euler products, we
find
\[
  \sum_{\fP}\bigl(1-\chi(\fP)\bigr)\Nm\fP^{-s}
   =\log\zeta_{M'}(s)-\log L(s,\chi)+O(1)\;\ge\;u-O(\log u),
\]
where $\fP$ runs over the primes of $M'$. Only an upper bound for
$L(s,\chi)$ is needed. Small values of $L(s,\chi)$ strengthen the
inequality, so we need no uniform zero-free region.

The primes at which $\chi$ ramifies lie above $S$ or the prime
factors of $\fb$. Their total contribution is $O(\log u)$ by
Mertens's theorem, since their norms are at most $Y^{n'}$ for large
$X$. The primes of norm at most $Y$ also contribute $O(\log u)$.
The primes of norm greater than $Z$ contribute $O(1)$ by partial
summation, as do the primes of relative degree greater than one
over $K$. For large $X$ every prime ramified in $M'/K$ is small.
Every remaining prime $\fP$ with $\chi(\fP)=-1$ lies above a prime
$\fp\in\mathcal P_z$ with $Y<\Nm\fp=\Nm\fP\le Z$, and at most $n'$ of
them lie above the same $\fp$. Since $1-\chi(\fP)=2$ at these
primes, division by $2n'$ gives \eqref{eq:excluded}.
\end{proof}

\section{Proof of Proposition~\ref{prop:count}}
\label{sec:characters}

Fix $A$ and a system of tests satisfying~\eqref{eq:weight}. In
Section~\ref{sec:example} we could read off the square class of each
$x-iy$ from the primes with label $i$, up to the factor $c_i$. We first
give the analogous factorisation for the $z_j$ in
Definition~\ref{def:tests}. We then expand the local conditions as in
the example. The sum in~\eqref{eq:weight} bounds the contribution
of the constant term at each prime where we impose sign conditions.
For each of the other terms we shall find two primes to which the
bilinear estimate of Lemma~\ref{lem:bilinear} applies.

\subsection{Generators for labelled primes}\label{sec:generators}
Let $\Omega\subseteq I$ be a $G$-orbit. Choose $b\in\Omega$ with
stabiliser $G_b$ and put $k=k_\Omega=M^{G_b}$. The labels in
$\Omega$ correspond to the $K$-embeddings of $k$ into $M$. Indeed,
for $i\in\Omega$ let $\tau_i$ be the restriction to $k$ of any
$g\in G$ carrying $b$ to $i$. Then
$\sigma\circ\tau_i=\tau_{\sigma i}$ for every $\sigma\in G$.

At a prime $\ft\notin S$, the orbits of $\sigma_\ft$ on $\Omega$
correspond to the primes of $k$ above $\ft$. The orbit of $i$
gives the prime $\tau_i^{-1}(\fP_\ft)$, of residue degree equal
to the length of the orbit. In particular, if $\ft$ has label
$\lambda_\ft\in\Omega$, the prime
\[
   \fq_\ft=\tau_{\lambda_\ft}^{-1}(\fP_\ft)
\]
has degree one over $\ft$, since $\sigma_\ft$ fixes $\lambda_\ft$.

We want a generator of $\fq_\ft$ up to squares, after multiplying
by one of finitely many ideals. Choose an integral ideal
$\fm=\fm_\Omega$ of $k$ such that every unit congruent to $1$
modulo $\fm$ is a square. For example, for each nontrivial class
$\varepsilon\in\cO_k^\times/\cO_k^{\times2}$ take an odd prime of
$k$ inert in $k(\sqrt\varepsilon)$, and let $\fm$ be their product.
Choose integral representatives prime to $\fm$ for all ray classes
modulo~$\fm$.

Enlarge $S$ to include the primes of $K$ below the moduli and
the representatives for all the orbits. This is harmless in
Proposition~\ref{prop:count}. For large $X$ the added primes are
small, so deleting them from a labelled ideal leaves the active
labels unchanged. The parity conditions at the deleted primes are
no longer required and all other tests still hold. There are only
boundedly many ways to restore the deleted factors.

For each $\ft\notin S$ and each possible label $\lambda_\ft\in\Omega$,
let $\fc_\ft$ be the chosen representative of the inverse ray class
of $\fq_\ft$. Choose $\pi_\ft\in k$ with
\[
  (\pi_\ft)=\fq_\ft\,\fc_\ft,\qquad \pi_\ft\equiv1\pmod{\fm}.
\]
Any two choices differ by a unit congruent to $1$ modulo $\fm$,
hence by a square. We suppress the dependence of $\fq_\ft$,
$\fc_\ft$ and $\pi_\ft$ on the label.
For related choices of generators and symbols attached to pairs of
primes, see Smith~\cite[\S3 and~\S5]{Sm26I}.

The generator $\pi_\ft$ belongs to the field $k$ attached to the
$G$-orbit $\Omega$ of $\lambda_\ft$, whereas the sign conditions for
$\sigma\in G$ are imposed in $F=M^{\langle\sigma\rangle}$. To obtain
an element of $F$ we take a product of conjugates. For a
$\sigma$-invariant function $v\colon I\to\F_2$ put
\begin{equation}\label{eq:Pi}
 \Pi_v(\ft)=\prod_{\substack{i\in\Omega\\v(i)=1}}\tau_i(\pi_\ft).
\end{equation}
Since $\sigma$ permutes the factors, $\Pi_v(\ft)$ lies in $F^\times$.

\begin{lemma}\label{lem:Pi}
Let $\fa$ be a labelled ideal and $\ft$ a prime factor of $\fa$.
\begin{itemize}
\item[(i)] For all $g\in G$ we have
$v_{g\fP_\ft}(\Pi_v(\ft))=v(g\,\lambda_\ft)$, and $\Pi_v(\ft)$ is a unit at
every prime of $M$ which lies neither above $S$ nor above~$\ft$.
\item[(ii)] If $z\in F^\times$ satisfies \eqref{eq:parity} with $v$ in
place of $v_j$, then there is a class $c\in F(S,2)$ such that
$z\equiv c\prod_{\ft\mid\fa}\Pi_v(\ft)$ modulo $F^{\times2}$.
\item[(iii)] If $v'$ and $v''$ are $\sigma$-invariant functions with
$v=v'+v''$, then in $F^\times/F^{\times2}$ we have
$\Pi_v(\ft)=\Pi_{v'}(\ft)\Pi_{v''}(\ft)$.
\end{itemize}
\end{lemma}

\begin{proof}
(i) Away from $S$, the only prime dividing $\pi_\ft$ is $\fq_\ft$,
with exponent one. The valuation of $\tau_i(\pi_\ft)$ at
$g\fP_\ft$ is the valuation of $\pi_\ft$ at
$\tau_{g^{-1}i}^{-1}(\fP_\ft)$, since $M/K$ is unramified at $\ft$.
This last prime equals $\fq_\ft$ precisely when $g^{-1}i=\lambda_\ft$,
as the orbit of $\lambda_\ft$ under $\sigma_\ft$ is a singleton. The
assertion follows from \eqref{eq:Pi}.

(ii) By (i) and \eqref{eq:parity}, the quotient of $z$ by the product
has even valuation at every prime of $M$ away from $S$, hence also
at every prime of $F$ away from $S$, since $M/F$ is unramified there.

(iii) In the quotient $\Pi_{v'}(\ft)\Pi_{v''}(\ft)/\Pi_v(\ft)$,
the factors which remain are the squares of the $\tau_i(\pi_\ft)$
with $v'(i)=v''(i)=1$. The product of these $\tau_i(\pi_\ft)$ lies
in $F$, as $\sigma$ permutes them.
\end{proof}

\subsection{A bilinear estimate}
Goldmakher and Louvel~\cite{GL13} proved a large sieve inequality for
quadratic Hecke families. In one of the two orders of summation below,
our characters need not be quadratic. We can use a simpler estimate
because we shall arrange for one variable to be much larger than the
other.

\Needspace{10\baselineskip}
\begin{lemma}\label{lem:bilinear}
Let $F$ be a number field of degree $n$, let $b_0\ge1$ be an integer and
let $\kappa>3n$. Let $P$ and $Q$ be real numbers with $P\ge Q^{\kappa}$
and $Q$ sufficiently large in terms of $F$, $b_0$ and $\kappa$. Let $q$ run
over any subset of the rational primes in $[Q,2Q)$. For each such
$q$ let $\chi_q$ be a ray class character of $F$
whose modulus has finite part dividing $b_0q\,\cO_F$ and which is ramified
at some prime above $q$. Then, for all complex numbers $a_q$ and $b_\fn$
of absolute value at most $1$ and all $U>0$,
\[
 \sum_q\ \sum_{\substack{P\le\Nm\fn<2P\\ q\Nm\fn\le U}}
   a_q\,b_\fn\,\chi_q(\fn)\;\ll_{F,b_0,\kappa}\;P\sqrt Q .
\]
\end{lemma}

\begin{proof}
Apply Cauchy--Schwarz in the ideal variable $\fn$ and expand the
square. The squared absolute value of the sum is at most
\[
 \Bigl(\sum_{P\le\Nm\fn<2P}1\Bigr)\ \sum_{q,q'}a_q\overline{a_{q'}}
   \sum_{\substack{P\le\Nm\fn<2P\\ \Nm\fn\le U/\max(q,q')}}
   \chi_q\overline{\chi_{q'}}(\fn).
\]
The first factor is $O(P)$, and the terms with $q=q'$ contribute $O(PQ)$
to the second. For $q\ne q'$ we take the product character modulo
the least common multiple of the two moduli, retaining all zero
values. Since $q>b_0$, the character $\chi_q\overline{\chi_{q'}}$
is ramified at a prime above $q$, hence nonprincipal, and the finite part
of its modulus divides $b_0qq'\,\cO_F$. Since $P\ge Q^{\kappa}\ge(4b_0Q^2)^n$,
Lemma~\ref{lem:lattice} bounds the inner sum by $O(Q^2P^{1-1/n})$.
Altogether the squared absolute value of the sum is
$\ll P\,(PQ+Q^4P^{1-1/n})\ll P^2Q$, because $Q^3\le P^{1/n}$.
\end{proof}

\subsection{Reserved and tested primes}\label{sec:reserved}
We shall reserve one large prime for each active $G$-orbit, omitting
the sign conditions there to avoid the reciprocal symbols of
Section~\ref{sec:example}. We must also omit the conditions at primes
too close in size to a reserved prime for Lemma~\ref{lem:bilinear}
to apply.

Fix $\kappa>3[M:\Q]$ and put $h=\lceil u/\log u\rceil$. To every large
prime $\fp$ we attach the dyadic interval $[2^a,2^{a+1})$ which contains
$\Nm\fp$. Two dyadic intervals $[P,2P)$ and $[Q,2Q)$ are \emph{separated}
if $P\ge Q^{\kappa}$ or $Q\ge P^{\kappa}$.

\begin{lemma}\label{lem:typical}
All but $O(Xe^{-u/2})$ of the squarefree ideals $\fa$ of $\cO_K$ of norm
at most $X$ have the following properties.
\begin{itemize}
\item[(a)] The ideal $\fa$ has at most $u^2$ prime factors, and at most
$h$ of them are small.
\item[(b)] The large prime factors of $\fa$ have degree one over $\Q$ and
lie above distinct rational primes.
\item[(c)] For every large prime factor $\fp$ of $\fa$, at most $h$ other
large prime factors of $\fa$ have a dyadic interval which is not separated
from that of~$\fp$.
\end{itemize}
\end{lemma}

\begin{proof}
We use Lemma~\ref{lem:sieve}(ii) several times. The first part of (a) is
\eqref{eq:fewprimes}. For the second part, the sum of $1/\Nm\fp$ over the
small primes is $\Lambda=4\log u+O(1)$, and
$\Lambda^{h}/h!=\exp(-u+o(u))$. An ideal which violates (b) is divisible
by a prime of norm $p^f>Y$ with $f\ge2$, or by two primes above the same
rational prime $p>Y$. The number of such ideals is
\[
  \ll X\biggl(\sum_{f=2}^{[K:\Q]}\ \sum_{p>Y^{1/f}}p^{-f}
             +\sum_{p>Y}p^{-2}\biggr)\ll XY^{-1/2}.
\]
For (c), let $\fp$ be a large prime, of norm $s$. A prime
whose dyadic interval is not separated from that of $\fp$ has norm
between $s^{1/(2\kappa)}$ and $s^{2\kappa}$, and the sum of the inverses
of the norms of the primes in this range is bounded by a constant $c$
which depends only on $K$ and $\kappa$. Hence the number of ideals of
norm at most $X$ which are divisible by $\fp$ and by more than $h$ such
primes is $\ll(X/s)\,c^{h}/h!$. Summing over $\fp$ we obtain
$\ll Xu\,c^{h}/h!=X\exp(-u+o(u))$.
\end{proof}

Let $\fa$ satisfy (a)--(c) and fix a labelling with active set $A$.
For each $G$-orbit $\Omega\subseteq A$ we \emph{reserve} the
large prime factor of $\fa$ of least norm among those whose label lies in
$\Omega$. A large prime factor of $\fa$ is \emph{tested} if its dyadic
interval is separated from the dyadic intervals of all the reserved
primes. In particular, reserved primes are not tested. By (a) and (c), at
most $h+r(h+1)=o(u)$ prime factors of $\fa$ are not tested, where
$r=\#I$.

\Needspace{12\baselineskip}
\subsection{Expansion of the tests}
Let $\fa$ be a labelled ideal with active set $A$ passing the tests.
Suppose that $\fa$ satisfies (a)--(c) of Lemma~\ref{lem:typical}.
Fix $\sigma\in G$ and $\alpha\in A^\sigma$, and write
$F=M^{\langle\sigma\rangle}$. By Lemma~\ref{lem:Pi}(ii) we have
\[
  z_j\equiv c_j\prod_{\ft\mid\fa}\Pi_{v_j}(\ft)
     \pmod{F^{\times2}},\qquad c_j\in F(S,2),\quad 1\le j\le d .
\]
The same $c_j$ works at every prime with Frobenius $\sigma$ and label
$\alpha$. We write $c$ for the whole family of classes, one tuple
$(c_1,\ldots,c_d)$ for each such pair $(\sigma,\alpha)$. There are
only $O(1)$ possibilities for $c$.

Now allow $\fa$ to be any squarefree ideal prime to $S$ of norm at most
$X$ satisfying (a)--(c), and $\lambda$ to be any labelling with active set $A$.
For each choice of $c$ we impose the sign conditions only at the tested
primes. At such a prime $\fp$ use the tuple for $\sigma=\sigma_\fp$
and $\alpha=\lambda_\fp$, and put $\fl=\fP_\fp\cap F$. The indicator of the
sign condition is
\begin{equation}\label{eq:factor}
 \Phi_\fp=\sum_{\varepsilon\in\cE_{\fp,\alpha}}
   \prod_{j=1}^d
   \frac{1+\varepsilon_j\,\sgn{c_j}{\fl}
     \displaystyle\prod_{\ft\mid\fa}\sgn{\Pi_{v_j}(\ft)}{\fl}}{2}.
\end{equation}
All these signs are defined. In particular, $\Pi_{v_j}(\fp)$ is a unit
at $\fl$ since $v_j(\alpha)=0$. For a given $\varepsilon$ the
product is $1$ if all $d$ signs agree with its entries, and $0$
otherwise. At most one $\varepsilon$ can contribute, even for
$d=0$, so $\Phi_\fp$ is either $0$ or $1$.

For every ideal counted in Proposition~\ref{prop:count} satisfying
(a)--(c), at least one choice of $\lambda$ and $c$ gives $\Phi_\fp=1$ at
every tested prime. By Lemma~\ref{lem:typical} the number of ideals
in the proposition is therefore at most
\begin{equation}\label{eq:majorant}
 \sum_{\fa}\sum_\lambda\sum_c\prod_{\fp\ \mathrm{tested}}\Phi_\fp
    +O(Xe^{-u/2}),
\end{equation}
where $\fa$, $\lambda$ and $c$ run over the choices just described. In this
sum the $z_j$ no longer appear. In particular we may now vary
the prime factors of $\fa$ without having to construct new $z_j$.

Expanding \eqref{eq:factor}, we obtain one term for each subset
$T\subseteq\{1,\ldots,d\}$. By Lemma~\ref{lem:Pi}(iii) this term is
\begin{equation}\label{eq:term}
 \Bigl(2^{-d}\sum_{\varepsilon\in\cE_{\fp,\alpha}}
       \prod_{j\in T}\bigl(\varepsilon_j\sgn{c_j}{\fl}\bigr)\Bigr)
       \prod_{\ft\mid\fa}\sgn{\Pi_v(\ft)}{\fl},
 \qquad v=\sum_{j\in T}v_j .
\end{equation}
The coefficient in parentheses has absolute value at most
$2^{-d}\#\cE_{\fp,\alpha}\le1$. Once $c$, the label and $T$ are fixed,
it depends only on $\fp$. We denote the subset chosen at $\fp$ by
$T_\fp$.

\subsection{The main term}
Suppose that every $T_\fp$ is empty. Then $v=0$ at each tested prime,
so \eqref{eq:term} reduces to $2^{-d}\#\cE_{\fp,\alpha}$. Fix $\fa$.
There are at most $(1+u^2)^r$ choices for the set of reserved primes,
and this set determines which primes are tested. For each choice we
bound the sum over labellings by allowing the label at each prime to
vary independently, keeping only the restrictions that it be fixed by
Frobenius and, at large primes, belong to~$A$.

A tested prime $\fp$ now contributes at most the sum in
\eqref{eq:weight} for $\sigma=\sigma_\fp$. This is at most $1$, and at
most $\eta$ if $\fp$ splits completely in $M$, where $0<\eta<1$ is the
sum in \eqref{eq:weight} for $\sigma=1$. Let $w$ be the multiplicative
function supported on squarefree ideals with $w(\fp)=\eta$ at large
primes which split completely in $M$ and $w(\fp)=1$ elsewhere. Each
untested prime contributes at most $r$, so replacing its weight by $w(\fp)$
costs a factor at most $r/\eta$. There are $o(u)$ untested primes.
Allowing also for the choices of $c$ and the reserved primes, we
obtain the upper bound $\exp(o(u))\sum_{\Nm\fa\le X}w(\fa)$.
The sum of $1/\Nm\fp$ over the large primes of norm at most $X$ which
split completely in $M$ is $u/[M:K]+O(\log u)$. Indeed, in Mertens's
theorem over $M$ the ramified primes and those of relative degree
greater than one contribute $O(1)$. Every remaining prime lies over a
completely split prime of $K$, each of which is counted $[M:K]$ times.
The small primes contribute $O(\log u)$. Lemma~\ref{lem:sieve}(i)
therefore gives
\[
  \exp(o(u))\sum_{\Nm\fa\le X} w(\fa)
        \ll X\exp\bigl(-(1-\eta)u/[M:K]+o(u)\bigr),
\]
so the constant term has the required bound for any
$0<\delta<(1-\eta)/[M:K]$.

\Needspace{10\baselineskip}
\subsection{The oscillating terms}
Suppose now that some $T_\fp$ is nonempty, and take $\fp$ of least norm
with this property. By Definition~\ref{def:tests}(a), the function
$v=\sum_{j\in T_\fp}v_j$ in \eqref{eq:term} does not vanish identically
on $A$. In a fixed ordering of the $G$-orbits in $A$, choose the
first orbit $\Omega$ containing a label $i$ with $v(i)=1$. Let $\fs$ be the reserved
prime for $\Omega$. We shall sum over $\fp$ and $\fs$ together.

First fix the product $\fb$ of the small prime factors, their labels
and the family $c$. List the large prime factors in order of increasing
norm. For each $\ft$ in this list record its dyadic interval,
Frobenius element, label and the ray class of $\fq_\ft$ from
Section~\ref{sec:generators}. These data determine the positions of
the reserved and tested primes. At each tested position record also
the subset chosen in \eqref{eq:term}. We now know the positions of
$\fp$ and $\fs$ in the list, as well as $v$ and $\Omega$. For a given
$\fb$ with its labels there are $\exp(O(u^3))$ possible lists of these
data. Indeed the length is at most $u^2$, each interval has
$O(\log X)$ possibilities and the other entries at each position
have boundedly many choices.

Fix all these data and the primes other than $\fp$ and $\fs$.
In the factor \eqref{eq:term} at $\fp$ the only sign involving
$\fs$ is $\sgn{\Pi_v(\fs)}{\fl}$, with $\fl=\fP_\fp\cap F$ and
$F=M^{\langle\sigma_\fp\rangle}$. There is no factor at $\fs$, since
$\fs$ is reserved. At any other tested prime the signs involving $\fp$
and $\fs$ occur as separate factors. Thus only one sign depends on
both varying primes. Smith~\cite[proof of Proposition~9.3]{Sm26} likewise fixes all but two
primes and separates the terms depending on just one of them.

The intervals of $\fp$ and $\fs$ are separated, so their relative
order is fixed and they lie over distinct rational primes. All the
remaining restrictions can be imposed on the two primes separately,
apart from $\Nm\fa\le X$. Consequently the sum has the form
\begin{equation}\label{eq:bilinearsum}
  \sum_{\Nm\fp\,\Nm\fs\le U}
     a(\fs)\,b(\fp)\,\sgn{\Pi_v(\fs)}{\fl},
\end{equation}
where $U$ is $X$ divided by the product of the norms of the fixed
prime factors of $\fa$, and $|a(\fs)|,|b(\fp)|\le1$. Both primes are
of degree one over $\Q$. Write $[P,2P)$ and $[Q,2Q)$ for their two
intervals, with $P\ge Q^\kappa$ and $Q\ge Y/2$. We claim that
\eqref{eq:bilinearsum} is $O(P\sqrt Q)$ in either order.

\subsection{The two orders of summation}
To apply Lemma~\ref{lem:bilinear} we must express the sign in
\eqref{eq:bilinearsum} as a character evaluated at the \emph{larger}
prime. When $\fp$ is larger this follows directly from its definition.
When $\fs$ is larger we shall use a ray class character of
$k_\Omega$.
For a bilinear estimate over two number fields with character
conditions in both variables, see Santens~\cite[Definition~4.19
and Proposition~4.21]{Sa23}.

\emph{Case $\Nm\fp>\Nm\fs$.} Fix $\fs$ and let $q$ be the rational
prime below it. The sign in \eqref{eq:bilinearsum} is the value at
$\fl$ of the quadratic character $\chi_\fs$ of $F$ attached to
$F(\sqrt{\Pi_v(\fs)})/F$. Since $v$ takes the value $1$ somewhere on
$\Omega$, there is $g\in G$ with $v(g\,\lambda_\fs)=1$. By Lemma~\ref{lem:Pi}(i),
$\Pi_v(\fs)$ has valuation one at $g\fP_\fs$, hence also at the prime
below it in $F$. Thus $\chi_\fs$ is ramified at a prime above $q$.
Also $\Pi_v(\fs)$ is a unit outside the primes above $S$ and $q$, so
the finite conductor divides $b_0q\,\cO_F$ for a fixed integer $b_0$.

There are at most $[K:\Q]$ choices of $\fs$ above each $q$. Splitting
the sum accordingly gives at most one character per $q$ in each sum.
The prime $\fl$ determines $\fp$ and has the same norm. Extending the
coefficients by zero to the other ideals of $F$, we can therefore apply
Lemma~\ref{lem:bilinear} with $\fn=\fl$ and $\chi_q=\chi_\fs$.
Here $\kappa>3[F:\Q]$.

\emph{Case $\Nm\fs>\Nm\fp$.} Fix $\fp$, put $\sigma=\sigma_\fp$,
and let $p$ be the rational prime below $\fp$. This time we want to
evaluate a character at $\fq_\fs$, a prime of the field $k=k_\Omega$
of Section~\ref{sec:generators}. We use the orbits of $\sigma$ in
$\Omega$ on which $v$ takes the value $1$. There is at least one such
orbit.

For each of these orbits $O$, take $i\in O$ and put
$\fr_O=\tau_i^{-1}(\fP_\fp)$. Distinct orbits give distinct primes of
$k$. If $f=\#O$, the residue field at $\fr_O$ is $\F_{p^f}$.
For $\pi\in k^\times$ a unit at all primes above $p$, the product
\[
  \prod_{i'\in O}\tau_{i'}(\pi)
    =\prod_{m=0}^{f-1}\sigma^m\tau_i(\pi)
\]
lies in $F$ and reduces modulo $\fP_\fp$ to the norm of
$\pi\bmod\fr_O$ from $\F_{p^f}$ to $\F_p$, since $\sigma$ acts by
Frobenius. The quadratic character of this norm is the quadratic
character of the original residue, even when $f$ is even. Indeed
\[
  N_{\F_{p^f}/\F_p}(x)^{(p-1)/2}=x^{(p^f-1)/2}.
\]
For large $X$, $\pi_\fs$ is a unit at all primes above $p$,
since $\fs$ lies above a different rational prime and $\fc_\fs$
is supported above~$S$. Applying the identity to each orbit in
\eqref{eq:Pi} gives
\begin{equation}\label{eq:reverse}
  \sgn{\Pi_v(\fs)}{\fl}=\prod_O\leg{\pi_\fs}{\fr_O},
\end{equation}
where the factors are quadratic residue symbols of~$k$.

Put $\fr=\prod_O\fr_O$ and $\fm=\fm_\Omega$. On principal fractional
ideals $(\beta)$ with $\beta\equiv1\pmod{\fm}$ and $\beta$ prime
to $\fr$, the rule
\[
  (\beta)\longmapsto\prod_O\leg{\beta}{\fr_O}
\]
is well defined, since such a generator is unique up to squares by
the choice of $\fm$. This character is trivial when
$\beta\equiv1\pmod{\fm\fr}$. It therefore induces a character on a
subgroup of the ray class group modulo $\fm\fr$. As this group is
finite abelian, the character extends to a complex character of the
whole group. Choose one such extension $\chi_\fp$ for each $\fp$,
independently of $\fs$.

The character $\chi_\fp$ need not be quadratic, but it is ramified at
every $\fr_O$. Indeed, by the Chinese remainder theorem we can take
$\beta$ to be a nonsquare unit modulo $\fr_O$ and congruent to $1$
modulo $\fm\fr/\fr_O$. Then $\chi_\fp((\beta))=-1$, so $\fr_O$
cannot be omitted from the modulus. The modulus divides
$b_0p\,\cO_k$ for a fixed integer $b_0$. By \eqref{eq:reverse},
\[
  \sgn{\Pi_v(\fs)}{\fl}=\chi_\fp(\fq_\fs)\,\chi_\fp(\fc_\fs).
\]
The ideal $\fc_\fs$ is fixed because we prescribed the ray
class of $\fq_\fs$ modulo $\fm$. Thus the second factor depends only
on $\fp$ and can be included in $b(\fp)$.
The prime $\fq_\fs$ determines $\fs$ and has the same norm. Splitting
the choices above $p$ as in the first case, we can apply
Lemma~\ref{lem:bilinear} over $k$ with $p$ in the role of $q$ and
$\fn=\fq_\fs$. This proves the claim.

Finally, for each remaining large prime in an interval $[B,2B)$
there are at most $[K:\Q]B$ choices. The product of all the left
endpoints, including $P$ and $Q$, is at most $X/\Nm\fb$ whenever
the sum is nonempty. The bound $O(P\sqrt Q)$ saves a factor
$Q^{1/2}\ge(Y/2)^{1/2}$ over $PQ$. Since the list has length at
most $u^2$, the contribution for each fixed list of data and labelled
$\fb$ is $\ll\exp(O(u^2))XY^{-1/2}/\Nm\fb$. There are $\exp(O(u^3))$
possible lists and at most $r^h$ labellings of $\fb$. As
$\sum_{\Nm\fb\le X}1/\Nm\fb\ll\log X$, the total contribution of the
oscillating terms to \eqref{eq:majorant} is at most
\[
  XY^{-1/2}\exp(O(u^3))
   =X\exp\bigl(-\tfrac12u^4+O(u^3)\bigr).
\]
This explains the choice $Y=\exp(u^4)$. Combining this estimate
with the bound for the constant term and the error in
\eqref{eq:majorant} proves Proposition~\ref{prop:count} for any
$0<\delta<\min\{1/2,(1-\eta)/[M:K]\}$.

\section{Double covers of curves}\label{sec:covers}

Let $D\to B$ be as in Proposition~\ref{prop:covers}. A point of degree
two above a $K$-point of $B$ accounts for the whole fibre. By
\eqref{eq:fibres} it suffices to count the ideals $\fa_L$ of norm
at most $X$ arising from such fibres. When $B=\PP^1$, we first treat the case of at least three active
labels. We postpone the remaining cases until after the treatment
of elliptic curves. Indeed, when there are six branch points and
exactly four have inactive labels, we use these four points to
construct double covers of $\PP^1$ of genus one. This allows us
to reduce the counting problem to the case of double covers of
elliptic curves (Section~\ref{sec:fewlabels}).

\subsection{The projective line}\label{sec:line}
Let $B=\PP^1$, with a coordinate $t$ for which the point at infinity is
not a branch point. Then $D$ has an affine equation
$w^2=a\prod_{i\in I}(t-\theta_i)$, where $a\in K^\times$, the
$\theta_i\in\Kbar$ are the branch points, and $r=\#I=2g(D)+2\ge6$. Let
$M$ be the field generated over $K$ by the $\theta_i$, and let
$G=\Gal(M/K)$ act on $I$ through its action on the branch points. After
rescaling $t$ we may assume that the $\theta_i$ are algebraic integers. We
enlarge $S$ so that it contains the primes which ramify in $M$, the
primes at which $a$ or one of the differences $\theta_i-\theta_j$ with
$i\ne j$ fails to be a unit, and the prime factors of a fixed set of
integral ideals representing the ideal classes of~$K$. Every $t\in K$ can
then be written as $t=x/y$ with $x,y\in\cO_K$ coprime outside $S$.

We may omit the fibre at infinity, which contributes at most one
field. Consider a fibre $\operatorname{Spec}L$ above $t=x/y\in K$.
Since $r$ is even,
\[
            L=K\Bigl(\sqrt{a\prod_i(x-\theta_i y)}\Bigr).
\]
Let $\ft\notin S$ and let $\fP$ be a prime of $M$ above $\ft$.
Since $M_\fP/K_\ft$ is unramified, the radicand has the same valuation
at $\fP$ and $\ft$. At most one factor $x-\theta_i y$ is divisible
by $\fP$, since otherwise $\fP$ would divide both $x$ and $y$.
Thus $\ft$ ramifies in $L$ precisely when one factor has odd
valuation at $\fP$. For $\fP=\fP_\ft$ denote its index by $\lambda_\ft$.
It is fixed by
$\sigma_\ft$ because $x$ and $y$ lie in $K$. This gives a labelling of
$\fa_L$. For all $i\in I$, $\ft\notin S$ and $g\in G$ we have
\begin{equation}\label{eq:lineparity}
 v_{g\fP_\ft}(x-\theta_i y)\equiv
 \begin{cases}1&\text{if }\ft\mid\fa_L\text{ and }i=g\,\lambda_\ft,\\
              0&\text{otherwise}\end{cases}\pmod2 .
\end{equation}
Let $A$ be the set of active labels. There are finitely
many possibilities for $A$, and we treat them separately. In this
subsection we assume that $\#A\ge3$. The case $\#A\le2$ is postponed to
Section~\ref{sec:fewlabels}.

Fix $\sigma\in G$ and $\alpha\in A^\sigma$. At a prime with label
$\alpha$ we know $x/y$ modulo the prime. Thus we can prescribe the
quadratic residue symbol of a product of the other factors provided
the power of $y$ that occurs is even. To have the product in
$F=M^{\langle\sigma\rangle}$ we also require the factors to be
permuted by $\sigma$.

Accordingly, let $v$ run through the $\sigma$-invariant functions
$I\to\F_2$ with
\[
          v(\alpha)=0,\qquad \sum_{i\in I}v(i)=0 .
\]
For each such $v$ put
\[
          z_v=\prod_{v(i)=1}(x-\theta_i y)\in F^\times .
\]
Equation~\eqref{eq:lineparity} gives \eqref{eq:parity} for $z_v$.
If $\fp\mid\fa_L$ has Frobenius $\sigma$ and label $\alpha$, then
$y$ is a unit at $\fP_\fp$ and $x/y\equiv\theta_\alpha\bmod\fP_\fp$.
Hence
\[
    \prod_{v(i)=1}(x/y-\theta_i)\equiv
    \prod_{v(i)=1}(\theta_\alpha-\theta_i)\pmod{\fl},
    \qquad\fl=\fP_\fp\cap F,
\]
as both products lie in $F$. The left side differs from $z_v$ by
an even power of $y$. Thus
\[
       \sgn{z_v}{\fl}
         =\Bigl[\prod_{v(i)=1}(\theta_\alpha-\theta_i)\Bigr]_{\fl},
\]
with both arguments units at $\fl$.

Restrict these functions to $A$ and choose $v_1,\ldots,v_d$ whose
restrictions form a basis of the image. Taking $z_j=z_{v_j}$, we
obtain just one allowed sign vector at $\fp$ from the formula above.
Thus $e_{\sigma,\alpha}=1$, and the inequality required in
Proposition~\ref{prop:count} becomes
\begin{equation}\label{eq:lineweight}
  \sum_{\alpha\in A^\sigma}2^{-d_{\sigma,\alpha}}\le1\quad(\sigma\in G),
  \qquad\text{with strict inequality for }\sigma=1 .
\end{equation}

Let $\nu$ be the number of orbits of $\sigma$ on $A$. We may
assign a value to each orbit other than $\{\alpha\}$, subject only
to the requirement that the sum of the values on $I$ be zero.
Only orbits of odd length contribute to this sum. If there is such
an orbit outside $A$, its value can be chosen to make the sum zero,
so $d_{\sigma,\alpha}=\nu-1$. Otherwise there is at most one relation
among the $\nu-1$ values, so $d_{\sigma,\alpha}\ge\nu-2$.

Put $m=\#A^\sigma$ and suppose that $m>0$. For the weak
inequality it suffices to show
$2^{d_{\sigma,\alpha}}\ge m$ for every $\alpha\in A^\sigma$. If
$\nu>m$, then $2^{d_{\sigma,\alpha}}\ge2^{m-1}\ge m$. Otherwise
$\sigma$ fixes $A$ pointwise and $m=\#A\ge3$. For $m\ge4$ we have
$2^{m-2}\ge m$. For $m=3$ the complement of $A$ has odd cardinality
since $r$ is even, so there is an orbit of odd length outside $A$
and $d_{\sigma,\alpha}=2$.

For $\sigma=1$ all orbits have length one. If $A\ne I$, the sum
in~\eqref{eq:lineweight} is $\#A/2^{\#A-1}\le3/4$. If $A=I$, the
single relation is nontrivial, so the sum is $r/2^{r-2}\le3/8$.
Proposition~\ref{prop:count} thus shows that the points $t$ with at least
three active labels give rise to $O(X/(\log X)^{\delta})$ ideals $\fa_L$
of norm at most~$X$.

\Needspace{11\baselineskip}
\subsection{Elliptic curves}\label{sec:elliptic}
Let $B=E$ be an elliptic curve with origin $O$. By Riemann--Hurwitz
the cover $D\to E$ has $2g(D)-2\ge2$ branch points. A pullback by
multiplication by $2$ gives us at least eight, enough for the
inequality~\eqref{eq:weight}. There is a second difficulty. The
analogue of a linear factor would be a function of odd order at
one branch point and even order everywhere else. No such function
exists, since a principal divisor has degree zero. A second pullback
allows us to take the four points above a single branch point together.

By Mordell--Weil we can write each point of $E(K)$ as
\[
  R+2Q,\qquad Q=R'+2T,\qquad Q,T\in E(K),
\]
with $R,R'$ in a fixed finite set of representatives of $E(K)/2E(K)$.
Fix $R,R'$ and pull back $D\to E$ by $Q\mapsto R+2Q$. The resulting
cover $D_1\to E$ has fibre at $Q$ equal to the original fibre at
$R+2Q$. Since $[2]$ is \'etale, the branch set $\{\beta_i:i\in I\}$
of $D_1\to E$ has $r=4(2g(D)-2)$ elements and is stable under translation by $E[2]$.

For $i\in I$ put $b_i=\beta_i-R'$, and call the
four points $h$ with $2h=b_i$ the \emph{halves} of $b_i$. We claim
that there is a function $f_i$ over $K(\beta_i)$ with
\begin{equation}\label{eq:halves}
  \divisor(f_i)=[2]^*(b_i)-2\,(b_i)-2\,(O),
\end{equation}
where $[2]^*(b_i)$ is the sum of the four halves. Indeed, the halves
form a coset of $E[2]$, so their sum in the group $E$ is $2b_i$.
The divisor on the right has degree zero and its points, counted with
multiplicity, sum to $O$. It is therefore principal. We choose $f_i$
for one representative of each Galois orbit and take its conjugates
for the other indices.

The order of $f_i$ is odd
exactly at the halves of $b_i$ (also if $b_i=O$, in which case $f_i$ has
order $-3$ at $O$). Since $R'+2T=\beta_i$ exactly when $T$ is a half of
$b_i$, the value $f_i(T)$ will play the role of $x-\theta_i y$. We discard
the finitely many points $T$ at which some $f_i$ has a zero or a pole.

Let $M$ be a finite Galois extension of $K$ over which the points of
$E[2]$ and the halves of all the $b_i$ are defined, and let
$G=\Gal(M/K)$ act on $I$. We enlarge $S$ so that outside $S$ the
extension $M/K$ is unramified, $E$ and $D_1\to E$ have good reduction, the
points in the supports of the divisors \eqref{eq:halves} remain distinct,
and \eqref{eq:halves} holds on the models with no vertical components.
We include all exceptional primes below for every choice of $R,R'$
and $i$ before forming $\fa_L$.

Now suppose that the fibre of $D_1\to E$ above $Q=R'+2T$ is
$\operatorname{Spec}L$. Let $\ft\notin S$ be a prime of $K$ and $\fP$ a prime of $M$
above $\ft$. We may test ramification over $M_\fP$, since the
extension $M_\fP/K_\ft$ is unramified.
Near $\beta_i$ the cover is given by adjoining the square root of
a local equation of $\beta_i$. Hence $\ft$ ramifies in $L$ if and
only if $Q$ is congruent to some
$\beta_i$ modulo $\fP$ and the intersection multiplicity
$(Q\cdot\beta_i)_\fP$ of the corresponding sections over the ring of
integers of $M_\fP$ is odd. The index $i$ is then unique. For
$\fP=\fP_\ft$ we denote it by $\lambda_\ft$. It is fixed by $\sigma_\ft$ because
$Q$ is $K$-rational. This labels $\fa_L$. Since multiplication by $2$
is \'etale, \eqref{eq:halves} gives
\[
  v_\fP(f_j(T))\equiv(Q\cdot\beta_j)_\fP\pmod2\qquad(j\in I).
\]
In other words, \eqref{eq:lineparity} holds with $f_i(T)$ in place of
$x-\theta_i y$.

\emph{All labels active.}
Fix $\sigma\in G$ and $\alpha\in I^\sigma$. For the tests take the
indicator functions $v_j$ of the orbits of $\sigma$ on $I$ other than
$\{\alpha\}$. If there are $\nu$ orbits in all, this gives $\nu-1$
independent functions. Put
\[
        \phi_j=\prod_{v_j(i)=1} f_i,\qquad z_j=\phi_j(T).
\]
The function $\phi_j$ is defined over $F=M^{\langle\sigma\rangle}$
and \eqref{eq:lineparity} for the $f_i(T)$ gives \eqref{eq:parity}.

Let $\fp$ have Frobenius $\sigma$ and put $\fl=\fP_\fp\cap F$.
For each half $h$ of $b_\alpha$ fixed by $\sigma$, take a local
parameter $t_h$ at $h$ over $F$. Each $\phi_j$ has even order at
$h$, so locally we may write
\[
             \phi_j=t_h^{2a_j}u_j,\qquad u_j(h)\ne0,
\]
with $u_j$ regular at $h$. Outside a fixed finite set of primes,
$u_j(T)$ and $u_j(h)$ are congruent units whenever $T$ reduces to $h$.
In this case
\[
             \sgn{\phi_j(T)}{\fl}=\sgn{u_j(h)}{\fl}.
\]
Take for $\cE_{\fp,\alpha}$ the set of vectors
$(\sgn{u_j(h)}{\fl})_j$ as $h$ runs through the $\sigma$-fixed halves.
This set is empty if there are no such halves.

If $\fp$ divides $\fa_L$ with label $\alpha$, then $T$ reduces
modulo $\fP_\fp$ to a half $h$ of $b_\alpha$. Since $T$ is
$K$-rational and the halves remain distinct on reduction, $\sigma$
fixes $h$. This one half determines the whole sign vector. Any two
such halves differ by a point of $E[2]$ fixed by $\sigma$. Thus
we may take $e_{\sigma,\alpha}=e_\sigma=\#E[2]^\sigma$ and
$d_{\sigma,\alpha}=\nu-1$.

We check \eqref{eq:weight}. Let $m$ be the number of labels fixed by
$\sigma$. We have to show that $m\,e_\sigma\le2^{\nu-1}$, with strict
inequality if $\sigma=1$, and we may assume that $m\ge1$. The points of
$E[2]$ fixed by $\sigma$ act freely by translation on the branch points
$\beta_i$ fixed by $\sigma$, so $e_\sigma$ divides $m$. If $m=r$ then
$\nu=r\ge8$ and $m\,e_\sigma\le4r<2^{r-1}$, which covers $\sigma=1$.
If $m<r$ then $\nu\ge m+1$. For $m\in\{1,2,4\}$ we have
$m\,e_\sigma\le m^2\le2^m$. For $m=3$ we have $e_\sigma=1$, and
for $m\ge5$ we have $4m\le2^m$.
Proposition~\ref{prop:count} therefore applies when all labels are active.

\emph{An inactive label.}
Suppose that $i$ is inactive. At every prime above a large prime factor
of $\fa_L$, the point $T$ reduces to a half belonging to a different
label. We can make all the corresponding local signs of $f_i(T)$
positive in one fixed extension.

Indeed, for every half $h$ of $b_j$ with
$j\ne i$, fix a local parameter $t_h$ over $M$ and write
$f_i=t_h^{2a_h}u_h$ with $u_h$ a unit at $h$. Here $a_h$ may be
negative. Let $M'/K$ be a fixed finite Galois extension containing
$M$ and all the $\sqrt{u_h(h)}$. Enlarge $S$ so these local expressions
hold on the models, with $u_h$ a unit along the section $h$.
If $T$ reduces to $h$ at such a prime, then $u_h(T)\equiv u_h(h)$.
By Hensel's lemma $f_i(T)$ is a square in every completion of $M'$
above that prime. By \eqref{eq:lineparity} for $f_i(T)$, odd valuations
outside $S$ occur only above small prime factors of $\fa_L$ carrying the label
$i$ at some prime of $M$. Lemma~\ref{lem:avoid} therefore leaves
only the case where $f_i(T)$ is a square in $M'$. Then $T$ lifts
to an $M'$-rational point of the double cover of $E$ whose function field
is obtained by adjoining $\sqrt{f_i}$. This cover is branched at the four
halves of $b_i$, so it has genus three, and by Faltings's theorem only
finitely many points $T$ can occur. This proves
Proposition~\ref{prop:covers} for elliptic curves.

\subsection{At most two active labels on the line}
\label{sec:fewlabels}
We return to the setting of Section~\ref{sec:line} and assume that
$\#A\le2$. The weight bound can fail here. If
$I=\{1,\dots,6\}$, $A=\{1,2\}$ and $\sigma=(3\,4)(5\,6)$, for instance,
every $\sigma$-invariant function on $I$ with sum zero has the
same value at $1$ and $2$. Thus
$d_{\sigma,1}=d_{\sigma,2}=0$ and the sum in \eqref{eq:lineweight} is
equal to $2$. We use the inactive labels, of which there are at least four.

Let $M'$ be the extension of $M$ generated by the square roots of all the
differences $\theta_i-\theta_j$ with $i\ne j$. It is Galois over $K$. Let
$i$ and $j$ be distinct inactive labels and consider
\[
  z=\frac{t-\theta_i}{t-\theta_j}
    =\frac{x-\theta_i y}{x-\theta_j y}.
\]
By \eqref{eq:lineparity} the valuation of $z$ is even at every prime of
$M'$ which lies neither above $S$ nor above a small prime factor of
$\fa_L$. At a prime above a large prime factor of $\fa_L$, with label
$\alpha\in A$, the element $z$ is a unit congruent to
$(\theta_\alpha-\theta_i)/(\theta_\alpha-\theta_j)$, which is a square in
$M'$. Hence $z$ is a square in the completion. By Lemma~\ref{lem:avoid},
applied to each pair of inactive labels, we may assume that all these
ratios are squares in~$M'$.

If there are at least five inactive labels, number five of them
$1,\ldots,5$. Then $t$ lifts to an $M'$-rational point of the cover
of $\PP^1$ obtained by adjoining
\[
          \sqrt{\frac{t-\theta_i}{t-\theta_5}}\qquad(1\le i\le4).
\]
The four square classes are independent even over $\Kbar(t)$, as one
sees by taking orders at their respective zeros. The cover has degree
$16$. There is ramification of index $2$ at each of the four zeros
and also at the common pole $\theta_5$, since the quotients of any
two radicands are units there and hence squares in the completed
local field over $\Kbar$. There is no other ramification. By
Riemann--Hurwitz the genus is $5$, so Faltings's theorem leaves only
finitely many $t$.

\emph{The sextic with four inactive labels.}
Here $r=6$ and $\#A=2$. Adjoining three square roots as above gives
a curve of genus one over $M'$, so we can no longer deduce finiteness.
To apply Section~\ref{sec:elliptic} we shall construct finitely many
curves of genus one over $K$ such that each $t$ lifts to a $K$-point
of one of them.

Write the equation of $D$ as
\[
          w^2=a f_2(t) f_4(t),\qquad
          f_2(t)=\prod_{i\in A}(t-\theta_i),\quad
          f_4(t)=\prod_{i\notin A}(t-\theta_i).
\]
Both factors are defined over $K$ since $A$ is $G$-stable. Pairing
the four factors of $f_4(t)$ shows that its value is a product of
two of the above ratios and a square. Thus $f_4(t)$ is a square
in $M'$. Its square class in $K$ belongs to the kernel of
\[
           K^\times/K^{\times2}\longrightarrow M'^\times/M'^{\times2},
\]
which is finite since its nontrivial elements correspond to quadratic
subextensions of $M'/K$. Let $c$ run over representatives of this kernel.
Then $t$ lifts to a $K$-point of one of the curves
\[
                         E_c\colon\quad cs^2=f_4(t).
\]

For each $E_c$ with a $K$-point, choose such a point as origin.
Adjoining $\sqrt{acf_2(t)}$ gives a double cover $D_c\to E_c$ branched
at the four points above the two zeros of $f_2$. The poles of $f_2$
at infinity have order two, so there is no further ramification and
$D_c$ has genus three. Above our point $(t,s)$ the residue field is
\[
             K\bigl(\sqrt{acf_2(t)}\bigr)
             =K\bigl(\sqrt{af_2(t)f_4(t)}\bigr)=L.
\]
We may therefore apply Section~\ref{sec:elliptic} to each of the
covers $D_c\to E_c$. This proves Proposition~\ref{prop:covers}.

\Needspace{9\baselineskip}
\section{The symmetric square in genus two}\label{sec:surface}

It remains to prove Proposition~\ref{prop:genus2}. Suppose that
$g=2$, and write $J$ for the Jacobian of $C$ and $K_C$ for its
canonical class. The Abel--Jacobi map
\[
  \pi\colon C^{(2)}\longrightarrow J,\qquad D\longmapsto[D-K_C]
\]
is now surjective. Indeed, by Riemann--Roch every class of degree
two other than $K_C$ contains a unique effective divisor. The fibre
above $0$ is the canonical pencil $|K_C|\simeq\PP^1$ and $\pi$ is an
isomorphism away from this fibre. Since there is just one geometric
exceptional curve, $\pi$ is the blow-up of $J$ at $0$
\cite[Tag~0C5R]{Stacks}.

\subsection{Two pullbacks}\label{sec:pullbacks}
Choose representatives for the finitely many classes in $J(K)/2J(K)$.
For each pair of representatives $R,R'$ define two surfaces by
\[
  \begin{aligned}
    \cB  &=\{(D,Q)\in C^{(2)}\times J : \pi(D)=R+2Q\},\\
    \cB' &=\{(D,Q,T)\in\cB\times J : Q=R'+2T\}.
  \end{aligned}
\]
The projections $\cB\to C^{(2)}$ and $\cB'\to\cB$ forget $Q$ and
$T$, respectively. Both are \'etale, being pullbacks of translates of
multiplication by $2$ on $J$.

Let $P$ be a new point over a quadratic extension $L/K$, with
$D=P+P'$ noncanonical. As in Section~\ref{sec:elliptic}, we can
choose $R,R'$ and $Q,T\in J(K)$ so that $(D,Q,T)\in\cB'(K)$.
Fix $R$ and $R'$. The pullback of $C\times C\to C^{(2)}$ to
$\cB$ has fibre $\operatorname{Spec}L$ above $(D,Q)$.

The inverse image of the diagonal in $\cB$ consists of sixteen
disjoint curves, which will serve as labels. We shall use $\cB'$
to determine the signs along them (Lemma~\ref{lem:sign}).

Write $V=J[2](\Kbar)$, a vector space of dimension four over $\F_2$.
Let $W_1,\ldots,W_6$ be the Weierstrass points, characterised by
$2W_i\sim K_C$. Fix one of them, say $W$, choose $b\in J(\Kbar)$
with $2b=-R$ and put
\[
  \Theta=\{[P-W]:P\in C\},\qquad D_x=b+x+\Theta,\qquad n_y=b+y
  \qquad(x,y\in V).
\]
Since blowing up commutes with \'etale base change, $\cB$ is the
blow-up of $J$ at the sixteen solutions $n_y$ of $R+2n_y=0$. Denote by $\Lambda_y$ the
exceptional curve over $n_y$ and by $\widetilde D_x$ the strict
transform of $D_x$.
Over $K(b)$ the substitution $Q\mapsto Q-b$ identifies
$\cB\to C^{(2)}$ with the $J[2]$-torsor described by
Skorobogatov~\cite[\S3.1, pp.~79--80]{Sk10}.

The branch locus of $C\times C\to C^{(2)}$ consists of the divisors
$2U$ with $U\in C$. Since $[2U-K_C]=2[U-W]$, the points of $\cB$
above $2U$ are exactly
\[
                   (2U,\,b+x+[U-W])\qquad (x\in V).
\]
For each $x$ this parametrises a curve mapping isomorphically to
$D_x$, hence equal to $\widetilde D_x$. The sixteen curves are
disjoint, since the first coordinate determines $U$ and the second
then determines $x$. Our original $Q$ lies on none of the $D_x$.
Indeed, $\pi(D)\ne0$ has a unique preimage and $D$ is off the diagonal.

Let $M$ be a finite Galois extension of $K$ over which $b$ and the
Weierstrass points are defined, and let $G=\Gal(M/K)$. Our set of labels
is $I=V$, the label $x$ standing for the curve $\widetilde D_x$.
The action on labels is affine. If $g_0$ denotes the usual linear
action of $g\in G$ on $J[2]$, then
\[
         g(D_x)=D_{x'},\qquad x'=g_0x+(gb-b)+[W-gW].
\]
By Lemma~\ref{lem:config}(ii) below, all the points of $V$ are
defined over $M$. We enlarge $S$ so that $M/K$ is unramified
outside $S$ and all the objects above
extend to smooth projective models over the ring of $S$-integers of $M$,
on which the curves $\widetilde D_x$ are still smooth and pairwise
disjoint.

Let $\ft\notin S$ be a prime of $K$ and $\fP$ a prime of $M$ above it.
Near $\widetilde D_x$ the double cover is given by adjoining the
square root of a local equation of $\widetilde D_x$.
As in Section~\ref{sec:elliptic}, the extension $M_\fP/K_\ft$ is
unramified. Thus $\ft$ ramifies in $L$ precisely when $(D,Q)$ meets
a branch curve at $\fP$ with odd intersection multiplicity.
This curve is then unique. For
$\fP=\fP_\ft$ we call the corresponding $x$ the label $\lambda_\ft$ of $\ft$. It
is fixed by $\sigma_\ft$ since $(D,Q)$ is $K$-rational. This gives
a labelling of $\fa_L$ even when $Q$ reduces to a point $n_y$.
Several curves $D_x$ pass through $n_y$, but on the blow-up their
strict transforms are disjoint.

\subsection{The Kummer configuration}\label{sec:config}
The curves $D_x$ and the points $n_y$ form Kummer's
$(16_6)$-configuration (see \cite[(1.5) and (1.10)]{Ke97}). Each of the
sixteen points lies on six of the curves, and each curve contains
six of the points. Put
$\cW=\{[W_i-W]:1\le i\le6\}\subset V$. This set has six elements, one of
which is~$0$.

\Needspace{11\baselineskip}
\begin{lemma}\label{lem:config}
\leavevmode
\begin{itemize}
\item[(i)] The point $n_y$ lies on $D_x$ if and only if $x-y\in\cW$.
\item[(ii)] The fifteen sums $w+w'$ of two distinct elements of $\cW$ are
the fifteen nonzero elements of~$V$.
\item[(iii)] Two distinct curves $D_x$, $D_{x'}$ pass through exactly two
common points $n_y$. They meet transversely at these two points and
nowhere else.
\item[(iv)] If $\ell$ is a nonzero linear form on $V$, the number of
$w\in\cW$ with $\ell(w)=1$ is $2$ or $4$. Consequently
$\sum_{w\in\cW}w=0$, and every affine hyperplane of $V$ contains $2$ or
$4$ elements of $y+\cW$, for each $y\in V$.
\end{itemize}
\end{lemma}

\begin{proof}
(i) The point $n_y$ lies on $D_x$ if and only if $y-x=[P-W]$ for some
$P\in C$. As $2(y-x)=0$, this forces $2P\sim2W$, so $P$ is a Weierstrass
point.

(ii) We have $[W_i-W]+[W_j-W]=[W_i+W_j-K_C]$. If this class were zero for
some $i\ne j$, or if two different pairs gave the same class, then
$W_i+W_j$ would be linearly equivalent to another effective divisor, and
hence canonical. This is not the case, because the effective canonical divisors are
the divisors $P+\iota P$, where $\iota$ is the hyperelliptic involution,
and $\iota W_i=W_i\ne W_j$.

(iii) By (i), the point $n_y$ lies on $D_x$ and on $D_{x'}$ if and only if
$x-y$ and $x'-y$ are two distinct elements of $\cW$ with sum $x+x'$. By
(ii) there is exactly one pair $\{w,w'\}$ with $w+w'=x+x'$, and then
$y=x+w$ or $y=x+w'$. Finally $D_x\cdot D_{x'}=\Theta^2=2$, by the
adjunction formula on $J$, so the two common points account for the whole
intersection.

(iv) Let $\rho$ be the number of $w\in\cW$ with $\ell(w)=1$. By (ii), the
eight elements of $V$ on which $\ell$ takes the value $1$ are the sums
$w+w'$ with $\ell(w)\ne\ell(w')$, so $\rho(6-\rho)=8$. Since $\rho$ is
even for every $\ell$, the sum of the elements of $\cW$ is zero. The last
assertion follows because $\ell(y+w)=\ell(y)+\ell(w)$.
\end{proof}

\subsection{Signs along a branch curve}
At a ramified prime the label specifies the branch curve, but the
point of reduction on it can vary. An \'etale double cover of a neighbourhood
of the curve may restrict to a geometrically nontrivial cover of
the curve itself. After the second pullback the restriction comes
from the ground field, so the sign is independent of the point
of reduction.

\begin{lemma}\label{lem:sign}
Let $\alpha\in V$, let $F$ be a finite extension of $K$ over which
$\widetilde D_\alpha$ is defined, and let $f$ be a nonzero rational
function on $\cB$ defined over $F$. Suppose that $f$ has even order
along $\widetilde D_\alpha$ and along every geometric irreducible
curve meeting it.

There is an element $\gamma\in F^\times$ with the following property
at all but finitely many primes $\fl$ of $F$. Let $\beta\in\cB(F)$
be the image of a point $\beta'\in\cB'(F)$ and suppose that $f$ is
regular and nonzero at $\beta$. If $\beta$ reduces to a point of
$\widetilde D_\alpha$ modulo $\fl$, then
\[
      v_\fl(f(\beta))\equiv0\pmod2,\qquad
      \sgn{f(\beta)}{\fl}=\sgn{\gamma}{\fl}.
\]
\end{lemma}

\begin{proof}
Let $\mathcal U\subset\cB$ be the complement of the curves along which
$f$ has odd order. This open subset contains $\widetilde D_\alpha$.
As $\cB$ is regular and the divisor of $f$ on $\mathcal U$ is twice a
divisor, we can write $f=u\varphi^2$ locally on $\mathcal U$, with $u$ a
unit. The double covers defined locally by the square roots of the units
$u$ glue to an \'etale double cover $\mathcal T\to\mathcal U$, whose
fibre at an $F$-rational point $\beta$ at which $f$ is regular and
nonzero is given by the square root of $f(\beta)$.

Let $C'_\alpha\subset\cB'$ be the inverse image of $\widetilde D_\alpha$.
Under the blow-down, $\widetilde D_\alpha$ is identified over
$\Kbar$ with a translate of the Abel--Jacobi image of $C$.
Thus over $\Kbar$, up to translation, $C'_\alpha\to\widetilde D_\alpha$
is the pullback of multiplication by $2$ along the Abel--Jacobi
embedding.
By \cite[Proposition~9.1]{Mi86b} this is a connected Galois cover
over $\Kbar$ with group $V$. Its fifteen nontrivial characters give
fifteen distinct connected double covers. These exhaust the connected
\'etale double covers of $\widetilde D_{\alpha,\Kbar}$, since by
Kummer theory
\[
          H^1_{\mathrm{\acute et}}(C_{\Kbar},\mu_2)\cong J[2](\Kbar).
\]
Consequently the restriction of $\mathcal T$ to $\widetilde D_\alpha$
either splits over $\Kbar$ or becomes a quotient of this $V$-cover
over $\Kbar$. In either case its pullback to $C'_\alpha$ splits
geometrically.

Since $C'_\alpha$ is geometrically connected, there are exactly
two geometric sections. The group $\Gal(\Kbar/F)$ permutes them
through a possibly trivial quadratic character. Thus there is $\gamma\in F^\times$
such that the pullback of $\mathcal T$ to $C'_\alpha$ is isomorphic to the
constant double cover given by the square root of~$\gamma$.

Exclude finitely many primes of $F$ so that $\cB$ and $\cB'$ have
smooth proper models, the cover on $\mathcal U$ remains \'etale,
and $2$ and $\gamma$ are units. We may also assume that the
isomorphism with the constant cover over $C'_\alpha$ extends over
these models.
By properness $\beta'$ extends to a section over the valuation ring
$\cO_\fl$ of $F_\fl$. Its reduction lies on $C'_\alpha$, so the section
defined by $\beta$ lies in $\mathcal U$. The pullback of
$\mathcal T$ along this section is an \'etale double cover of
$\operatorname{Spec}\cO_\fl$, with generic fibre given by the square root
of $f(\beta)$ and special fibre by the square root of the reduction of
$\gamma$. Since $2$ is a unit, the cover over $\cO_\fl$ is given by the square
root of a unit. Its residue class agrees with that of $\gamma$ modulo
squares. By Hensel's lemma $f(\beta)/\gamma$ is a square in $F_\fl$,
as required.
\end{proof}

\subsection{When the active labels span the affine space}\label{sec:spanning}
Let $A$ be the active set for the labelling of $\fa_L$ constructed
in Section~\ref{sec:pullbacks}. Suppose first that
$A$ is not contained in any affine hyperplane of $V$. Fix $\sigma\in G$
and $\alpha\in A^\sigma$. To construct the tests we take $\alpha$
as origin and use the linear forms invariant under $\sigma$.
More precisely, if $\sigma_0$ is the linear part of $\sigma$, take
a basis $v_1,\ldots,v_d$ of the space of functions
\[
           v_\ell(x)=\ell(x-\alpha),
           \qquad \ell\in V^\vee,\quad \ell\circ\sigma_0=\ell .
\]
They vanish at $\alpha$ and are $\sigma$-invariant since $\sigma$
fixes $\alpha$. Their restrictions to $A$ are linearly independent,
as the differences $x-\alpha$ with $x\in A$ span $V$.

We shall obtain one sign vector for each choice of prime and label.
When $\sigma=1$ the four basis elements therefore give a sum
$\#A/2^4$ in~\eqref{eq:weight}. If $A=V$ this is $1$, whereas
Proposition~\ref{prop:count} requires strict inequality. In this
case, and only for $\sigma=1$, we add the fifth function
\[
                   v_5=\mathbf 1_{V\setminus(\alpha+\cW)}.
\]
It vanishes at $\alpha$ since $0\in\cW$. It takes the value $1$ at
ten points, whereas every nonzero $v_\ell$ does so at eight. It is
therefore independent of the four basis elements.

Let $v$ be one of these functions and let $I_v$ be the set of $x\in V$
with $v(x)=1$. We seek a function on $J$ with odd order along
exactly the $D_x$ for $x\in I_v$, and with even order along every
exceptional curve on $\cB$. For this we use three properties of
$I_v$, namely
\begin{equation}\label{eq:supports}
  \#I_v\ \text{is even},\qquad\sum_{x\in I_v}x=0,\qquad
  \#\bigl(I_v\cap(y+\cW)\bigr)\ \text{is even for all }y\in V .
\end{equation}
If $v=v_\ell$ then $I_v$ is an affine hyperplane. It has eight elements,
their sum is zero, and the third property is
Lemma~\ref{lem:config}(iv). If $v=v_5$ then $I_v$ is the complement of
$\alpha+\cW$. It has ten elements, their sum is zero because
$\sum_{w\in\cW}w=0$, and $I_v\cap(y+\cW)$ has four elements if
$y\ne\alpha$, by Lemma~\ref{lem:config}(ii), and none if $y=\alpha$.

The first two properties give $\sum_{x\in I_v}(x-\alpha)=0$.
Since $D_x$ is the translate of $D_\alpha$ by $x-\alpha$, the theorem
of the square~\cite[Theorem~6.7 and Remark~6.9]{Mi86a} gives a principal divisor
\[
        \divisor(f_v)=\sum_{x\in I_v}D_x-\#I_v\cdot D_\alpha .
\]
This divisor is defined over $F=M^{\langle\sigma\rangle}$. Applying
Hilbert's Theorem~90 to the scalar ratios of conjugate generators,
we may choose $f_v$ over $F$.

On blowing up $n_y$, each curve passing through $n_y$ contributes
its coefficient to the order along $\Lambda_y$, since the curves
are smooth. By Lemma~\ref{lem:config}(i) this order is
\[
        \#\bigl(I_v\cap(y+\cW)\bigr)
             -\#I_v\cdot\mathbf 1_{\alpha\in y+\cW}.
\]
It is even by~\eqref{eq:supports}. Thus the only curves on $\cB$
along which $f_v$ has odd order are the $\widetilde D_x$ with
$x\in I_v$. In particular, they are all disjoint from
$\widetilde D_\alpha$.

Enlarge $S$ to exclude vertical components of the divisors of all the
functions used here and in Section~\ref{sec:pencil}, and all exceptional
primes in the applications of Lemma~\ref{lem:sign}. There are only
finitely many choices, independent of $Q$ and $X$.

Since $Q$ lies on none of the $D_x$, we may put $z_j=f_{v_j}(Q)$.
To calculate $v_\fP(z_j)$ at a prime $\fP$ of $M$ away from $S$,
intersect the section $(D,Q)$ with the divisor of $f_{v_j}$ on
$\cB$. Modulo two we need only count intersections with the curves
$\widetilde D_x$ for which $v_j(x)=1$. Since the branch curves are
disjoint, $v_\fP(z_j)$ is odd precisely when the prime below $\fP$ divides $\fa_L$ and its
label $x$ at $\fP$ satisfies $v_j(x)=1$. This gives~\eqref{eq:parity}.

Now let $\fp$ be a large prime factor of $\fa_L$ with Frobenius
$\sigma$ and label $\alpha$, and put $\fl=\fP_\fp\cap F$. The
point $(D,Q)$ reduces to a point of $\widetilde D_\alpha$ modulo
$\fl$ and lifts to $(D,Q,T)\in\cB'(K)$. Lemma~\ref{lem:sign} gives
$\sgn{z_j}{\fl}=\sgn{\gamma_j}{\fl}$ with $\gamma_j\in F^\times$
fixed once $\sigma,\alpha,j$ are given. Thus we take
$e_{\sigma,\alpha}=1$.

It remains to check~\eqref{eq:weight}. Let $\mu=\dim\ker(\sigma_0-1)$.
The invariant linear forms are those vanishing on
$(\sigma_0-1)V$, so their space also has dimension $\mu$ and
$d_{\sigma,\alpha}\ge\mu$. The fixed labels in $V$, if any, form a
coset of $\ker(\sigma_0-1)$. Thus $\#A^\sigma\le2^\mu$ and each
summand is at most $2^{-\mu}$. For $\sigma=1$ the sum is $\#A/16<1$
if $A\ne V$, and $16/2^5=1/2$ if $A=V$. Proposition~\ref{prop:count} therefore
gives the required bound for the ideals $\fa_L$ whose active labels are
not contained in an affine hyperplane.

\subsection{Active labels in a hyperplane}\label{sec:pencil}
Suppose now that $A$ is contained in an affine hyperplane. Let
$H=\{x\in V:\ell(x)=c\}$ be the other hyperplane parallel to it,
where $\ell$ is a nonzero linear form and $c\in\F_2$. Thus every
label in $H$ is inactive.

As in Section~\ref{sec:fewlabels}, we seek a function whose value
is a local square above every large prime dividing $\fa_L$. To deal
with square values in a fixed number field, we shall express this
function in terms of a pencil on $J$. We want the function of the
pencil parameter to have two simple zeros and two simple poles, so
that adjoining its square root gives a curve of genus one.

We therefore seek to pair the eight theta translates indexed by
$H$ into four members of the pencil. If just two of them pass through $n_y$,
they must form a pair. Otherwise $n_y$ would lie on two members of
the pencil and hence on all four.

By Lemma~\ref{lem:config}(iv), one value of $\ell$ occurs at just
two elements $w_1,w_2$ of $\cW$. Put $\omega=w_1+w_2$. Since
$\omega\ne0$ and $\ell(\omega)=0$, translation by $\omega$ partitions
$H$ into four pairs. Denote the four corresponding divisors
$D_x+D_{x+\omega}$ by $\Gamma_1,\ldots,\Gamma_4$. By the theorem
of the square each is linearly equivalent to $D_0+D_\omega$,
since the two translations from $D_0$ add up to $\omega$. Choose
sections $s_1,\ldots,s_4$ of $\cO_J(D_0+D_\omega)$ over $M$ with
divisors $\Gamma_1,\ldots,\Gamma_4$, respectively.

\Needspace{8\baselineskip}
\begin{lemma}\label{lem:pencil}
\leavevmode
\begin{itemize}
\item[(i)] There is a set $Z$ of eight of the points $n_y$ such that any
two of the divisors $\Gamma_\mu$ meet transversely at the points of $Z$
and nowhere else. Each of the remaining eight points $n_y$ lies on both
components of one $\Gamma_\mu$ and on no other.
\item[(ii)] The sections $s_1,\dots,s_4$ span a vector space of
dimension~$2$.
\end{itemize}
\end{lemma}

In Keum's description~\cite[(1.10)(iii)]{Ke97}, the hyperplane
giving the four pairs in~(i) is $\{y\in V:n_y\in Z\}$.
Over $\mathbb C$, after
translation by $-b$, the linear dependence of any three of the
$s_\mu$ is a theta relation recorded by
Schottky~\cite[p.~233]{Sch89}.

\begin{proof}
(i) Let $y\in V$. By Lemma~\ref{lem:config}(i), the labels $x\in H$ with
$n_y\in D_x$ are the $y+w$ with $w\in\cW$ and $\ell(w)=c+\ell(y)$. If
$c+\ell(y)$ is the value taken twice, these are $y+w_1$ and $y+w_2$,
which form one of the four pairs. Otherwise there are four such labels,
and no two of them form a pair, since $w+w'=\omega$ only for
$\{w,w'\}=\{w_1,w_2\}$ by Lemma~\ref{lem:config}(ii). Thus $n_y$ lies on
exactly one component of each $\Gamma_\mu$. Let $Z$ be the set of the
eight points of the second kind. For $\mu\ne\mu'$ the intersections
at $Z$ are transverse by Lemma~\ref{lem:config}(iii) and account for
$\Gamma_\mu\cdot\Gamma_{\mu'}=(2\Theta)^2=8$.

(ii) On $\Gamma_1$ the section $s_2$ has simple zeros precisely at
$Z$. Hence for $s=s_3$ or $s_4$ the quotient $s/s_2$ is regular on
$\Gamma_1$. This curve is connected, reduced and proper, so the
quotient is constant, say $a$. Then $s-a s_2$ vanishes on $\Gamma_1$
and is a multiple of $s_1$. Thus $s_1,s_2$ span, and they are
independent since their divisors differ.
\end{proof}

It follows that $\phi=(s_1:s_2)$ defines a rational map
$J\dashrightarrow\PP^1$ with base locus $Z$. Since $s_3$ and $s_4$
are linear combinations of $s_1$ and $s_2$, we have
\[
             f_H=\frac{s_1s_2}{s_3s_4}=\rho\circ\phi
\]
for a rational function $\rho$ on $\PP^1$. The four sections are
pairwise nonproportional. Thus $\rho$ has two simple zeros and two
simple poles, all defined over $M$. The double cover
$\psi\colon E\to\PP^1$ obtained by adjoining $\sqrt\rho$ has
genus one, and we take one of its ramification points as origin.

On $J$ we have $\divisor(f_H)=\Gamma_1+\Gamma_2-\Gamma_3-\Gamma_4$.
By Lemma~\ref{lem:pencil}(i) the order along $\Lambda_y$ is $0$
if $n_y\in Z$ and $\pm2$ otherwise. On $\cB$ the function $f_H$ therefore has
odd order precisely along the curves $\widetilde D_x$ with $x\in H$.
For each $\alpha\notin H$ apply Lemma~\ref{lem:sign} to $f_H$ over
$M$ and denote the resulting constant by $\gamma_\alpha$. Fix a finite
Galois extension $M'/K$ containing $M$ and all $\sqrt{\gamma_\alpha}$.

At any prime $\fP$ of $M'$ above a large prime factor of $\fa_L$ the
label at $\fP\cap M$ is active, hence outside $H$. Thus
Lemma~\ref{lem:sign} makes $f_H(Q)$ a square in $M'_\fP$. As in
Section~\ref{sec:spanning}, odd valuations outside $S$ can occur only
above prime factors of $\fa_L$ with a label in $H$ at some prime
of $M$. Such factors are necessarily small.
By Lemma~\ref{lem:avoid} it remains to consider square values in $M'$.

In this last case $\phi(Q)$ lifts to some $e\in E(M')$.
The group $E(M')$ may be infinite. We therefore keep track of $Q$
as well as $e$. Let $\mathcal Y$ be the closure in $J\times E$ of
\[
       \{(U,e')\in (J\setminus Z)\times E:\phi(U)=\psi(e')\}.
\]
Over $J\setminus Z$ this is a finite flat double cover, being the
pullback of $\psi$. Since $f_H$ has a simple zero along each component
of $\Gamma_1$, it is not a square in $\Kbar(J)$. Thus the generic
fibre over $\Kbar(J)$ is integral. By flatness the cover, and hence
its closure $\mathcal Y$, is geometrically integral.

If $\mathcal Y(M')$ were Zariski dense, Faltings's theorem on
subvarieties of abelian varieties~\cite{Fa94} would express $\mathcal Y$
as a finite union of translates of abelian subvarieties of $J\times E$.
By irreducibility it would itself be one such translate. Its
projection to $J$ is dominant and generically finite, so after
translation it would be an isogeny, hence \'etale. But the extension
of function fields is obtained by adjoining $\sqrt{f_H}$ and is
ramified along the components of $\Gamma_1$. This is a contradiction.

The Zariski closure of $\mathcal Y(M')$ therefore has dimension at
most one. Once $R,R'$ and $H$ are fixed, this closure is independent
of $Q$ and $X$. Since it contains $(Q,e)$, projecting to $J$ and
applying $Q\mapsto R+2Q$ puts $\pi(D)$ in a fixed proper closed
subset of $J$. Its inverse image in $C^{(2)}_{\Kbar}$ is proper,
so Corollary~\ref{cor:proper} gives $O(X/(\log X)^\delta)$ fields.
There are only finitely many choices of $R,R',A$ and $H$. This proves
Proposition~\ref{prop:genus2} and completes the proof of
Theorem~\ref{thm:main}.

\section*{Acknowledgements}
The authors used ChatGPT (OpenAI, June–December 2026) and Claude (Anthropic, September–December 2026) to assist with the development of mathematical arguments, proof checking and preparation of the manuscript. The latest models used were GPT-6.3 Astra and Claude Fable 5.2, respectively. In particular, the technical analytic arguments in Sections \ref{sec:labels} and \ref{sec:characters}, including proofs of auxiliary lemmas used in the proof for Proposition \ref{prop:count}, were developed with the aid of these tools. ChatGPT was also used to refine parts of the genus-two argument in Section \ref{sec:surface}, to revise the exposition and notation. All mathematical arguments were checked in detail and revised to make their connections with the relevant literature explicit. The authors take full responsibility for the content of the paper.

\end{document}